\documentclass[12pt,reqno]{amsart}
\advance \topmargin by -\headheight
\advance \topmargin by -\headsep
\evensidemargin \oddsidemargin
\usepackage{color}
\usepackage{amsmath}
\usepackage{amsfonts}
\usepackage{mathrsfs}
\usepackage{amsthm}

\newcommand{\R}{\mathbb{R}}
\newcommand{\C}{\mathbb{C}}
\newcommand{\T}{\mathbb{T}}

\newcommand{\Z}{\mathbb{Z}}
\newcommand{\N}{\mathbb{N}}
\renewcommand{\epsilon}{\varepsilon}

\newcommand{\E}{\mathop{\mathbb{E}}}

\usepackage[pagebackref,colorlinks=true,urlcolor=blue,linkcolor=blue,citecolor=blue]{hyperref}
\usepackage[capitalize]{cleveref}
\newtheorem{theorem}{Theorem}[section]
\newtheorem{problem}[theorem]{Problem}
\newtheorem{proposition}[theorem]{Proposition}
\newtheorem{question}[theorem]{Question}

\newtheorem{lemma}[theorem]{Lemma}
\newtheorem{corollary}[theorem]{Corollary}
\numberwithin{equation}{section}
\renewcommand{\d}{~\mathrm{d}}

\theoremstyle{remark}
\newtheorem{remark}[theorem]{Remark}
\newtheorem{example}[theorem]{Example}
\newtheorem{definition}[theorem]{Definition}

\theoremstyle{plain}
\newtheorem*{namedthm}{\namedthmname}
\newcounter{namedthm}
\makeatletter
	\newenvironment{named}[2]
	{\def\namedthmname{#1}
	\refstepcounter{namedthm}
	\namedthm[#2]\def\@currentlabel{#1}}
	{\endnamedthm}
\makeatother
\definecolor{ggreen}{RGB}{0,200,0}
\definecolor{rred}{RGB}{150,0,70}
\definecolor{yyellow}{RGB}{250,210,0}
\definecolor{bblue}{RGB}{0,10,250}

\title{Infinite sets with few differences}

\author{Joel Moreira}
\address{Mathematics Institute, Zeeman Building, University of Warwick, Coventry CV4 7AL, United Kingdom}
\email{joel.moreira@warwick.ac.uk}

\author{Akshat Mudgal}
\address{Mathematics Institute, Zeeman Building, University of Warwick, Coventry CV4 7AL, United Kingdom}
\email{Akshat.Mudgal@warwick.ac.uk}


\begin{document}

\maketitle

\begin{abstract}
    We prove a qualitatively optimal structure theorem for infinite sets $A \subseteq \mathbb{Z}^s$ satisfying $d_*(A-A) \leq (2 + \delta)d^*(A)$, where $d_*(A)$ and $d^*(A)$ denote the lower and upper Banach densities of $A$ respectively and where $\delta>0$ is assumed to be sufficiently small and $s\in\N$ is arbitrary. We use a combination of ideas from analysis, additive combinatorics and ergodic theory.
\end{abstract}

\section{Introduction}

An important topic in additive combinatorics concerns classifying sets of integers which do not expand significantly under arithmetic operations. 
Given non-empty sets $A, B \subseteq \mathbb{Z}$, we define the sumset $A+B$ and the difference set $A-B$ as
\[ A+ B = \{ a + b : a \in A, b \in B\} \ \ \text{and} \ \ A - B = \{ a- b : a \in A, b \in B\}. \]
Given $K \geq 1$, one is interested in classifying which finite sets $A \subset \mathbb{Z}$ satisfy either $|A+A| \leq K|A|$ or $|A-A| \leq K|A|$. This investigation was initiated by Freiman \cite{Fr1973} in the 1960s and obtaining optimal quantitative results towards this still remains a central open question in additive combinatorics, see \cite{Ra2025, Sa2013}. 
Apart from being interesting in their own right, such results often have many applications to other questions in number theory, harmonic analysis and combinatorics, see \cite{Go1998, GGMT2025, Mu2024, Sa2013}.  
One particular variation of this question was raised recently by Green. 

\begin{question}[{\cite[Problem 30]{Gr}}] \label{greenconjecture}    Given a finite set $A \subset \mathbb{Z}$ such that $|A-A| \leq K|A|$ for some $K \geq 1$, does there exist a large subset $A'$ of $A$ which `obviously' satisfies $|A'-A'| \leq (K+o(1))|A'|$?
\end{question}

In other words, given a set $A \subset \mathbb{Z}$ with small doubling, can one find a large subset $A'\subseteq A$ which is 
structured  in an algebraic sense that 
trivially implies that $|A'-A'| \leq (K+o(1))|A'|$? When $K = 2 + o(1)$, this is answered by the classical  
Freiman's $3k-4$ theorem \cite{Fr1959, Fr1962} which implies that for any $\delta \in (0,1)$ and any large finite set $A \subseteq \mathbb{Z}$ with $|A-A| < (2 + \delta)|A|$, one can find an arithmetic progression $P \subseteq \mathbb{Z}$ such that $A \subseteq P$ and 
\[ |A|/|P| \geq 1/(1 + \delta) - o(1). \] Now, set $A' = A \cap P$ and note that just from the latter structural information, one can immediately deduce that
\[ |A-A| \leq |P-P| < 2|P| \leq (2 + 2\delta + o(1))|A|. \]
This approximates the hypothesis $|A-A| \leq (2 + \delta)|A|$ if $\delta$ is taken to be small.

Until recently, there was no answer to Question \ref{greenconjecture} for any choice of $K > 3$. Eberhard--Green--Manners \cite{EGM2014} answered this question in affirmative when $K < 4 $ as a key result towards resolving the Erd\H{o}s sum-free set conjecture. 
More precisely, given $\varepsilon >0$, they proved that for any set $A \subset \mathbb{Z}$ satisfying $|A-A| \leq (4 - \varepsilon)|A|$, there exists an arithmetic progression $P\subset\Z$ satisfying 
\[ |P| \gg_{\varepsilon}|A| \ \ \text{and} \ \ |A \cap P|/|P| \geq 1/2 + c\varepsilon\]
for some absolute constant $c>0$. Upon setting $A' = A \cap P$, one can quickly check that 
\[ |A'-A'| \leq |P-P| < 2|P| \leq (4 - c'\varepsilon)|A'| \]
for some constant $c'>0$. Thus, the above characterisation is optimal when $K < 4$. 
On the other hand, when $K \geq 4$ is close to $4$, one must have to deal with both one and two dimensional structures. Indeed, define a \emph{$2$-dimensional progression} $Q$ to be a set of the form 
\[ Q = a_0 + \{a_1 l_1 + a_2 l_2 : 1 \leq l_1 \leq L_1 \ \text{and} \ 1 \leq l_2 \leq L_2 \}\]
for some suitable integers $a_0, a_1, a_2$ and $L_1, L_2 \geq 2$ such that $|Q| = L_1L_2$. One can check that $|Q-Q| \leq 4|Q|$.

An affirmative answer to Question \ref{greenconjecture} when $K \leq 4 + \delta$ for small  $\delta >0$ was provided very recently by Jing and the second author \cite{JM2026}. They proved that for any sufficiently small constant $\delta >0$, whenever $|A-A|\leq (4 + \delta)|A|$,  one can find either an arithmetic progression $P$ such that 
\[ |P| \gg_{\delta} |A| \ \ \text{and} \ \ |A \cap P|/|P| \geq 1/2 - \varepsilon(\delta), \]
or a $2$-dimensional progression $Q$ such that
\[ |Q| \gg_{\delta} |A| \ \ \text{and} \ \ |A \cap Q|/|Q| \geq 1 - \varepsilon(\delta), \]
where $\varepsilon(\delta) \to 0$ as $\delta \to 0$. Here, again, one can check that in either case, the sets $A' = A \cap P$ and $A'' = A \cap Q$ both trivially satisfy 
\[|A'-A'|/|A'| \leq 4 + O(\varepsilon(\delta)) \ \ \text{and} \ \  |A''- A''|/|A''| \leq 4 + O(\varepsilon(\delta)). \]
Thus, this classification is qualitatively optimal. 

Despite the significant amount of activity in the finite setting, there are very few results about classifying sets with small doubling in the infinite setting. 
Given a set $A \subset \mathbb{Z}$, we define the \emph{upper density} and \emph{upper Banach density} to be
\begin{equation*} 
    \bar d(A):=\limsup_{N\to\infty}\frac{|A\cap[N]|}N,\qquad\text{ and }\qquad d^*(A):=\lim_{N\to\infty}\max_{M\in\Z}\frac{|A\cap[M,M+N]|}N
\end{equation*}
respectively, where $[N] = \{1,2,\dots, N\}$. Note that $d^*(A)\geq \bar d(A)$ for every $A \subseteq \mathbb{Z}$, but, for example, if $A=\bigcup_{n\in\N}[n^3,n^3+n]$ then $d^*(A)=1$ while $\bar d(A)=0$.

\begin{remark}
    These densities are, in some sense, more robust than the natural density $d(A) = \lim_{N \to \infty} |A \cap [N]|/N$ which may or may not exist. In fact, there exist sets $A \subseteq \mathbb{Z}$ such that $d(A)$ exists, but $d(A-A)$ does not exist.
\end{remark}

More general notions of density can be defined using the notion of \emph{F\o lner sequence} in $(\Z,+)$, which is a sequence $\Phi=(\Phi_N)_{N\in\N}$ of finite subsets of $\Z$ satisfying
$$\forall n\in\Z,\qquad\lim_{N\to\infty}\frac{\big|(\Phi_N+n)\cap\Phi_N\big|}{|\Phi_N|}=1.$$
Any sequence of intervals with lengths tending to infinity is a F\o lner sequence, and in some sense every F\o lner sequence in $(\Z,+)$ is ``made up'' of sequences of intervals.
Given a F\o lner sequence $\Phi$ and $A\subset\Z$ we define
$$\bar d_\Phi(A)=\limsup_{N\to\infty}\frac{|A\cap\Phi_N|}{|\Phi_N|},\qquad\text{ and }\qquad d_\Phi(A)=\lim_{N\to\infty}\frac{|A\cap\Phi_N|}{|\Phi_N|}, $$
provided the limit exists. 
Note that for any $\Phi$ and $A\subset\Z$ there exists a subsequence $\Psi$ of $\Phi$ such that $d_\Psi(A)$ exists and equals $\bar d_\Phi(A)$.
It turns out that $d^*(A)=\max_{\Phi}d_\Phi(A)$ where the maximum is taken over all F\o lner sequences for which the implicit limit exists.

We now consider an infinite version of Question \ref{greenconjecture}.

\begin{question} \label{mainquestion1}
Given $K \geq 1$ and an infinite set $A \subseteq \mathbb{Z}$, when do we have $d^*( A-A)  \leq Kd^*(A)?$ 
\end{question}

Even the case $K=2$ of this is very hard; indeed if one were to replace $A-A$ by $A+A$ and the upper Banach density by natural density, this resembles the following question of Erd\H{o}s--Graham \cite[pg. 51]{EG1980} from the 1980s that still remains open (despite some recent remarkable progress \cite{AR2026}).

\begin{problem} \label{erdosgraham}
Classify all sets $A, B \subset \mathbb{N}$ such that $d(A), d(B), d(A+B)$ all exist, $d(A), d(B) >0$ and $d(A+B) = d(A) + d(B)$. 
\end{problem}

In this paper we address the case $K=2+\delta$ of \cref{mainquestion1}.
Note that any suitably defined random set $A$ with density $1/2$ within an arithmetic progression satisfies $d^*(A-A) \leq 2d^*(A)$. 
Another family of infinite sets with doubling $2$ are certain types of \emph{one-dimensional Bohr sets}. 

\begin{definition}[Bohr sets]\label{def_bohr}
    Given $s,d\in\N$, a finite abelian group $H$, a  group homomorphism $\pi:\Z^s\to K:=H\times\T^d$, and an open and non-empty set $U\subset K$ with finitely many connected components, the set $\{n\in\Z^s:\pi(n)\in U\}$ is called a \emph{$d$-dimensional Bohr set}. 
\end{definition}
We warn the reader that there are other definitions of Bohr sets in the literature, not all equivalent.
\begin{example}\label{example_bohr}
    Let $\alpha\in\R$ be irrational, let $q\in\Z$ and, for each $h\in[q]$ let $I_h\subset\T$ be an interval. Then the set $\{n\in\Z:\{n\alpha\}\in I_h\text{, where }h\equiv n\bmod q\}$ is a one dimensional Bohr set in $\Z$.
\end{example}
The condition that $U$ in \cref{def_bohr} has finitely many connected components insures that Bohr sets, in some sense, resemble those described in this example.
 
One-dimensional Bohr sets correspond to $2$-dimensional progressions in the finitary world.
Indeed, it is known that an (appropriately defined) finite, low-dimensional Bohr set contains a dense low-dimensional progression, see  \cite[\S4.4]{TV2006}  and \cite[\S8]{JM2026}.

Returning to the setting of infinite sets, Erd\H{o}s--Graham \cite{EG1980} noted that  if $B\subset\Z$ is a special type of $1$-dimensional Bohr set then $d^*(B-B) = 2d^*(B)$.  
A direct corollary of our main result states that any set $A\subset\Z$ satisfying $d^*(A-A) \leq (2 + \delta)d^*(A)$ for sufficiently small $\delta >0$ arises essentially from the two examples above.  
Thus, defining the \emph{lower Banach density} 
\[ d_*(A):=\lim_{N\to\infty}\min_{M\in\Z}\frac{|A\cap[M,M+N]|}N,\]
we answer Question \ref{mainquestion1} when $K = 2 + \delta$ in the following manner.

\begin{corollary} \label{maintheoreminteger}
    For every $\eta>0$ there exist $\delta>0$ such that for any set $A\subset\Z$ there exists a F\o lner sequence $\Phi$, for which at least one of the following hold: 
    \begin{enumerate}
        \item $d_*( A-A   )\geq(2+\delta)d^*(A)$, or
        \item $d_\Phi(A\cap P)>d(P)\left(\tfrac12-\eta\right)$ for an infinite arithmetic progression $P$, or
        \item There exists a one-dimensional Bohr set $B\subset\Z$ such that $d_\Phi(A\triangle B)<\eta$.
    \end{enumerate} 
\end{corollary}
\begin{remark}
The Bohr set found in part (3) above has the form described in \cref{example_bohr}.
\end{remark}

Our main result strengthens \cref{maintheoreminteger} in two ways. 
We look at the set of popular differences instead of the entire difference difference set $A-A$, and we study small doubling for sets $A \subseteq \mathbb{Z}^s$ for any $s \geq 1$. 
In order to state this we need one more definition, and so, we define a F\o lner sequence in $\mathbb{Z}^s$  to be a sequence $\Phi = (\Phi_N)_{N \in \mathbb{N}}$ of finite sets in $\mathbb{Z}^s$ such that for any $h \in \mathbb{Z}^s$, one has $\lim_{N \to \infty} | (\Phi_N + h)\cap \Phi_N|/|\Phi_N| = 1$. 
Lower and upper Banach density in $\Z^s$ are defined by
\[d_*(A):=\min_{\Phi}d_\Phi(A),\qquad d^*(A):=\max_{\Phi}d_\Phi(A),\]
where the minimum and maximum are taken over all F\o lner sequences.

\begin{theorem}[Main Theorem] \label{maintheorem}
    For every $\eta>0$ there exist $\delta >0$ such that for any $s \in \mathbb{N}$, any set $A\subseteq\Z^s$ there exists $\epsilon>0$ and a F\o lner sequence $\Phi$, for which at least one of the following hold: 
    \begin{enumerate}
        \item $d_*( \{n \in \mathbb{Z}^s: d^*(A \cap (A-n)) > \varepsilon \} )\geq(2+\delta)d^*(A)$, or
        \item $d_\Phi(A\cap P)>d(P)\left(\tfrac12-\eta\right)$ where $P$ is a co-set of some finite index subgroup of $\mathbb{Z}^s$, or
        \item There exists a one-dimensional Bohr set $B\subset\Z^s$ such that $d_\Phi(A\triangle B)<\eta$.
    \end{enumerate} 
\end{theorem}

It is natural to ask whether one can deduce a stronger result where in conclusion (2) of Theorem \ref{maintheorem}, one can further obtain that $d_{\Phi}(A \setminus P) = o(1)$. This fails spectacularly. 

\begin{example}
    Consider integers $r,q$ such that $2\leq r < q/2$. Let $A_1 = \{ x + q \cdot n : n \in \mathbb{N}, \ x \in [r] \}$ so that $d(A_1) = r/q$.    Then 
    \[ (A_1 - A_1) \cap \mathbb{N} = \mathbb{N}  \cap  \{ x + q \cdot n : n \in \mathbb{Z}, x \in (-r, r) \}   \]
    and
    \[ d(A_1 - A_1) =  (2r - 1)/q = (2 - 1/r) d^*(A_1). \]
    Moreover, one can find a suitably chosen random subset $A \subseteq A_1$ which satisfies 
    \[ d(A) = (1 + 1/(2r))^{-1} d(A_1) \ \ \text{and} \ \ d(A-A) = d(A_1-A_1) \leq (2 - 1/(2r^2))d(A).   \]
    Note that the sets $A_1$ and $A$ are not concentrated in any single arithmetic progression.
\end{example}

It is also natural to ask, whether in the spirit of the conjecture of Erd\H{o}s and Graham, one could weaken the hypothesis of Theorem \ref{maintheorem} and make it asymmetric. This also fails to hold, but for more subtle reasons. 

\begin{example}
Let 
$$A:=\bigcup_{n\in\N}\big[(2n)^2,(2n+1)^2-\sqrt{n}\big),\qquad B:=\bigcup_{n\in\N}\big[(2n-1)^2,(2n)^2-\sqrt{n}\big).$$
Then $d(A)=d(B)=1/2$ (in particular they exist) and $A-B$ is cofinite, but $(A-n)\cap B$ is finite for every $n\in\Z$, so there are no popular differences.    
\end{example}

\begin{remark}
    A natural point of comparison for Corollary \ref{maintheoreminteger} is a recent structure theorem of Ackelsberg--Richter \cite{AR2026} which concerns  sets $A, B \subseteq \mathbb{N}$ with $d(A+B) = d(A) + d(B)<1$ where $A$ satisfies the strict restriction
\begin{equation} \label{residuerestriction}
    \forall a,q \in \mathbb{N}, \ \ A \cap (q\cdot \mathbb{Z} + a) \neq \emptyset .
\end{equation}
In particular, the symmetric case of their result implies essentially that a set $A \subset \mathbb{N}$ which satisfies \eqref{residuerestriction} and $d_\Phi(A+A) = 2d(A)$ is (up to zero density) a one-dimensional connected Bohr set.
In comparison, Corollary \ref{maintheoreminteger} operates in a more general setting: the restriction \eqref{residuerestriction} in unnecessary, the natural density of $A$ need not exist, and only the comparatively weaker doubling bound $d_*(A-A) \leq (2 + \delta)d^*(A)$ is necessary.  
Moreover, our proofs generalise to the higher dimensional case as described in Theorem \ref{maintheorem}. 

On the other hand, our methods can not  prove structure theorems about \emph{sumsets} of sets of positive integers. 
This is primarily because we actually analyse popular difference sets, that is, differences $n \in \mathbb{Z}$ for which $d^*(A \cap (A-n))>0$. 
For contrast, for any set $A \subset \mathbb{N}$ and any $n \in \mathbb{N}$, the set $A \cap (n -A)$ is always finite, and so no sum is ``popular''.
\end{remark}

Our proof strategy for Theorem \ref{maintheorem} can be split into two main steps. The first of these involves transferring the problem from infinite sets of integers to understanding convolutions of continuous functions on the group $H \times \mathbb{T}^d$, where $H$ is a finite abelian group and $\mathbb{T} = \mathbb{R}/\mathbb{Z}$. This involves applications of a variety of ideas from ergodic theory, including the Furstenberg correspondence principle and the Jacobs-de Leeuw-Glicksberg decomposition. The second step then involves proving an analogous result over the group $H \times \mathbb{T}^d$.  Thus, let the finite group $H = \{h_1, \dots, h_q\}$ for some $q \in \mathbb{N}$, let  $K = H \times \mathbb{T}^d$ and let $m_K$ be the normalised Haar measure on $K$. For any bounded functions $F, G : K \to \mathbb{R}$, we define $F*G : K \to \mathbb{R}$ by setting
\[ F * G (x)  = \int_K F(y) G(x-y) \d m_K. \]
For any function $F: \mathbb{T}^d \to \mathbb{R}$, we define $F^*: \mathbb{T}^d \to \mathbb{R}$ by setting $F^*(x) = F(-x)$ for all $x \in \mathbb{T}^d$. Our main structure theorem over   $K$ is as follows.

\begin{theorem} \label{iteratecor}
     Let $1 > \eta' > \delta' > \varepsilon'$
    be positive real numbers such that $\delta'$ is sufficiently small in terms of $\eta'$, and $\varepsilon'$ is sufficiently small in terms of $\delta'$.  Let $F : K \to [0,1]$ be a continuous function satisfying 
    \[ \alpha:=\int_K F \d m_K >0. \]
    Then  one of the following must hold. 
    \begin{enumerate}
        \item \label{lng1}
        There exists some $h' \in H$ such that
        \[ \mathbb{E}_{h \in H}\  m_{\mathbb{T}^d}(\{ x \in \mathbb{T}^d : (F(h, \cdot) * F^*(h', \cdot))(x)  \geq \varepsilon' \big\}\Big) \geq \alpha( 2+ \delta').  \]
        \item \label{lng2}
        There exists some non-trivial continuous homomorphism $\varphi: \mathbb{T}^d \to \mathbb{T}$ and, for each $h\in H$, an interval $I_h \subseteq \mathbb{T}$ such that  
        \[ \E_{h\in H} \int_{\mathbb{T}^d} \big|F(h,\cdot ) - 1_{I_h}\circ\varphi \big| \d m_{\T^d}  < 2\eta'. \]
 
    \item \label{lng3} We have
        \[\frac1{|H|}\left|\left\{h\in H:\int_{\T^d}F(h,\cdot)\d m_{\T^d}\geq\frac12-\eta'\right\}\right|\geq2\alpha\epsilon'\]
        \end{enumerate}
\end{theorem}

\subsection*{Outline}
In \S\ref{prelim}, we prove and record a variety of results from ergodic theory that we will use in order to prove Theorem \ref{maintheorem}. In \S\ref{mainthmreduction}, we will reduce the proof of Theorem \ref{maintheorem} to proving Theorem \ref{iteratecor}. \S\S\ref{struct1}--\ref{struct4} are then used to prove Theorem \ref{iteratecor}.

\subsection*{Notation}

We use Vinogradov notation, that is, we write $X \ll_z Y$ or $X = O_z(Y)$ to mean that $|X| \leq CY$ where $C >0$ is some constant depending only on the parameter $z$. We also denote $e(x) = e^{2 \pi i x}$ for every $x$ in $\mathbb{R}$ or $\mathbb{T} = \mathbb{R}/\mathbb{Z}$. Given two sets $A,B$, we define $A \Delta B = (A \setminus B) \cup (B \setminus A)$.

\subsection*{Acknowledgements}
AM is supported by a Leverhulme early career fellowship  ECF-2025-148.
JM is supported by the EPSRC Frontier Research Guarantee grant EP/Y014030/1.

\subsection*{AI Declaration}
This paper is entirely human-generated and entirely written by the authors. 
AI was used to check a final draft which led to the correction of several typos.

\section{Preliminaries} \label{prelim}

For our purposes, a \emph{measure preserving system}, or m.p.s., is a tuple $(X,\mu,T)$ where $X$ is a compact metric space, $T=(T^n)_{n\in\Z^s}$ is an action of $\Z^s$ on $X$ where for each $n\in\Z^s$ the map $T^n:X\to X$ is a homeomorphism and $\mu$ is a Borel probability measure on $X$ invariant under $T$ in the sense that $\mu(T^{-n}A)=\mu(A)$ for every Borel set $A\subset X$ (here we use the slight abuse of notation of denoting by $T^{-n}A:=\{x\in X:T^nx\in A\}$). 
A m.p.s. $(X,\mu,T)$ is \emph{ergodic} if any Borel set $A\subset X$ satisfying $T^{-n}A=A$ for every $n\in\Z^s$ must have $\mu(A)\in\{0,1\}$.
Equivalently, a system is ergodic if and only if every $f\in L^2$ satisfying $f\circ T^n=f$ for every $n\in\Z^s$ is constant.
We often write $T^nf$ to denote the composition $f\circ T^n$.

Given a m.p.s. $(X,\mu,T)$ and a F\o lner sequence $\Phi$, a point $a\in X$ is \emph{generic along $\Phi$} if the empirical measures $\E_{n\in\Phi_N}\delta_{T^na}$ converge as $N\to\infty$ to $\mu$ in the weak$^*$ topology. In other words, if for every $F\in C(X)$,
$$\int_X F\d\mu=\lim_{N\to\infty}\E_{n\in\Phi_N}F(T^na).$$
This has the following nice consequence: for any clopen set $E \subseteq X$, since the function $1_E$ is continuous, we get that
\[ \mu(E) = d_{\Phi}( \{ n \in \mathbb{Z}^s : T^n a \in E \}). \]
An \emph{eigenfunction} for a m.p.s. is a vector $f\in L^2$ whose orbit $\{T^nf:n\in\Z^s\}$ is contained in a one-dimension subspace.
Given an eigenfunction $f$ and $n\in\Z^s$, we must have $f \circ T^n = c f$ for some $c \in \mathbb{C}$. The measure preserving property would subsequently imply that $|c| = 1$, which in turn means that $|f|$ is $T$-invariant.
When the system is ergodic, this means that $|f|$ must be a constant. After normalizing we may then consider only eigenfunctions with $|f|\equiv1$.
A function $f\in L^2$ is an eigenfunction if and only if there exists $\lambda\in\T^s$ (called the \emph{eigenvalue}) such that $f\circ T^n=e(\lambda\cdot n)f$ for every $n\in\Z^s$.
Eigenfunctions may not be continuous in general.
\begin{definition}
    We say that a measure preserving system $(X,\mu,T)$ has \emph{topological eigenfunctions} if for every eigenfunction $f\in L^2(X)$ there exists a continuous function $g\in C(X)$ such that $f=g$ $\mu$-a.e. and $T^ng(x)=e(\lambda\cdot n)g(x)$ for every $n\in\Z^s$ and $x\in X$ (where $\lambda\in\T^s$ is the corresponding eigenvalue).
\end{definition}

We will make use of the following version of Furstenberg's correspondence principle.

\begin{lemma}[Furstenberg's correspondence principle, cf. {\cite[Theorem 2.5]{KMRR26+}}]\label{lemma_correspondence}
    Let $A\subset\Z^s$. Then there exist a F\o lner sequence $\Phi$ in $\Z^s$, an ergodic system $(X,\mu,T)$ with topological eigenfunctions, a generic point $a\in X$ along $\Phi$ and a clopen set $E\subset X$ with $\mu(E)=d^*(A)$ such that $A=\{n\in\Z^s:T^na\in E\}$.
\end{lemma}
\begin{corollary}\label{cor_correspondence}
    Let $A\subset\mathbb{Z}^s$ and let $(X,\mu,T)$, $E,a$ and $\Phi$ be given by \cref{lemma_correspondence}. Then for every $n\in\mathbb{Z}^s$, we have
    \[d^*\big(A\cap(A-n)\big)\geq d_\Phi\big(A\cap(A-n)\big) =\mu(E\cap T^{-n}E).\]
\end{corollary}
\begin{proof}
    Since $E$ is clopen and $T$ is continuous, also $E\cap T^{-n}E$ is clopen, and hence its indicator function is continuous. As $a$ is generic along $\Phi$ this implies that 
    \[\mu(E\cap T^{-n}E)=\lim_{N\to\infty}\E_{m\in\Phi_N}1_E(T^ma)1_{E}(T^{n+m}a)=d_\Phi\big(A\cap(A-n)\big).\]
    The inequality follows from the fact that the upper Banach density is the maximal density over all F\o lner sequences.
\end{proof}

Next, we need the fundamental decomposition into weak-mixing and compact vectors.

\begin{lemma}[Jacobs-de Leeuw-Glicksberg decomposition, cf. \cite{J56, dLG61}]\label{lemma_jdlgdecomposition}
    Given a measure preserving system $(X,\mu,T)$ any $f\in L^2$ has a decomposition $f=f_{wm}+f_c$ where $f_{wm}$ is a \emph{weak mixing function} in the sense that
    $$\forall \epsilon>0,\ \forall g\in L^2,\qquad d^*\Big(\Big\{n\in\Z^s:\left|\int_XT^nf_{wm}\cdot g\d\mu\right|>\epsilon\Big\}\Big)=0,$$
    and $f_c$ is \emph{compact}, which means it belongs to the closed linear span of eigenfunctions.

    Moreover, the subspaces of weak-mixing and compact functions are orthogonal. As constant functions are compact, in particular we have $\int_Xf_c\d\mu=\int_Xf\d\mu$ and if $f:X\to[0,1]$, then also $f_c:X\to[0,1]$.
\end{lemma}

\begin{corollary}\label{cor_jdlg}
    Let $(X,\mu,T)$ be a m.p.s., let $f\in L^2$ and let $f=f_c+f_{wm}$ be its decomposition as given by \cref{lemma_jdlgdecomposition}.
    Also let $\rho\in L^\infty(X)$ be a compact function.
    Then for every $\epsilon>0$,
    \[d^*\left(\left\{n\in\Z^s:\left|\int_X\rho\cdot f\cdot T^nf\d\mu-\int_X\rho\cdot f_c\cdot T^nf_c\d\mu\right|>\epsilon\right\}\right)=0.\]
\end{corollary}
\begin{proof}
We can decompose
    \[\int_X\rho\cdot f\cdot T^nf\d\mu
    =
    \int_X\rho\cdot f_c\cdot T^nf_c\d\mu+\int_X\rho\cdot f_{wm}\cdot T^nf_c\d\mu+\int_X\rho\cdot f\cdot T^nf_{wm}\d\mu.\]
   Note that $\rho\cdot T^nf_c$ is compact for every $n\in\Z^s$, and hence it is orthogonal to $f_{wm}$, so that the middle term is zero.
   Since $f_{wm}$ is weak mixing, the last term is only larger than $\epsilon$ in absolute value for a zero upper Banach density set of $n$, and the conclusion follows.
\end{proof}

\begin{definition}
    Given measure preserving systems $(X,\mu,T)$ and $(Y,\nu,S)$, a \emph{topological factor map} is a continuous map $\pi:X\to Y$ satisfying $\pi\mu=\nu$ and $\pi\circ T^n=S^n\circ\pi$ for every $n\in\Z^s$ and $x\in X$.
For each $1\leq j\leq m$ we denote by $\vec e_j\in\Z^m$ the $j$-th canonical basis vector.
\end{definition}

\begin{lemma}[cf. {\cite[Section 3]{Walters82}} or {\cite[Section 3]{Furstenberg81}}]\label{lemma_Kroneckerfactor}

    Let $(X,\mu,T)$ be an ergodic m.p.s. with topological eigenfunctions and let $g_1,\dots,g_m\in L^2$ be normalized eigenfunctions. 
    Then there exists a closed subgroup $K\subset\T^m$ and a homomorphism $\theta:\Z^s\to K$ such that the rotation action $R=(R_n)_{n\in\Z^s}$ on $K$ given by $R^nt=t+\theta(n)$ is ergodic for the Haar measure $m_K$ on $K$ and there is a topological factor map $\pi:(X,\mu,T)\to(K,m_K,R)$ satisfying $g_j(x)=\rho_j\cdot e\big(\vec e_j\cdot\pi(x)\big)$ $\mu$-a.e. for each $j=1,\dots,m$, where $\rho_j\in\mathbb{S}^1$ is a rotation constant.
\end{lemma}

\begin{proof}
For each $i\in\{1,\dots,m\}$ let $\lambda_i\in\T^s$ be the eigenvalue of $g_i$.
Since the system has topological eigenfunctions we can assume that each $g_i$ is continuous and satisfies $g_i(T^nx)=e(\lambda_i\cdot n)g_i(x)$ for every $x\in X$.
Since $g_i$ is normalized we can find a continuous $\tilde g_i:X\to\T$ such that $g_i(x)=e(\tilde g_i(x))$ for every $x\in X$. 
Note that $\tilde g_i(T^nx)=\tilde g_i(x)+\lambda_i\cdot n$.

For each $n\in\Z^s$, let 
\[\theta(n)=\big(\lambda_1\cdot n,\dots,\lambda_m\cdot n\big)\in\T^m\]
and let $R^nt:=t+\theta(n)$ for every $t\in\T^m$.
Let $K\subset\T^m$ be the closure of $\theta(\Z^s)$.
    Let $\pi_0:X\to\T^m$ be the function $\pi_0(x)=(\tilde g_1(x),\dots,\tilde g_m(x))$ and note that $R^n\pi_0(x)=\pi_0(T^nx)$ for every $x\in X$ and every $n\in\Z^s$. 
    The co-set $t+K$ of $K$ containing $\pi_0(x)$ is invariant under $T$, so by ergodicity almost every $x\in X$ is mapped under $\pi_0$ to a single co-set $t_0+K$. 
   Now, define $\pi(x)=\pi_0(x)-t_0$, so that $\pi:X\to K$ for $\mu$-a.e. $x\in X$. The final conclusion $g_j(x)=\rho_j\cdot e\big(\vec e_j\cdot\pi(x)\big)$ now follows directly from the construction.
\end{proof}

We make use of the following application of the ergodic theorem for uniquely ergodic systems.
\begin{lemma}\label{lemma_uniquelergodicrotation}
    Let $K$ be a compact abelian group, denote by $m_K$ its normalized Haar measure, let $\theta:\Z^s\to K$ be a homomorphism with a dense image and let $L\subset K$ be a set whose boundary satisfies $m_K(\partial L)=0$.
    Then 
    \[
    d_*(\{n\in\Z^s:\theta(n)\in L\})=m_K(L)
    \]
\end{lemma}
\begin{proof}
    The indicator function $1_L$ is Riemann integrable (i.e., the points of discontinuity have measure zero), so for any well distributed sequence $(x_n)_{n\in\Z^s}$ taking values in $K$ and any F\o lner sequence $\Phi$ we have
    \[
    \lim_{N\to\infty}\E_{n\in\Phi_N}1_L(x_n)=\int_K1_L\d m_K=m_K(L).
    \]
    Since the image of $\theta$ is a dense subgroup, the rotation $R_\theta^n:x\mapsto x+\theta(n)$ is uniquely ergodic on $K$. 
    In particular the sequence $\theta(n)$ is well-distributed on $K$ (see, e.g., \cite[Theorem 6.19]{Walters82} for $s=1$; the proof extends effortlessly to any $s$) and the conclusion follows.
\end{proof}

\section{Proof of Theorem \ref{maintheorem}} \label{mainthmreduction}

The goal of this section is to prove \cref{maintheorem} whose statement we now recall.

\begin{named}{\cref{maintheorem}}{}
    For every $\eta>0$ there exist $\delta> 0$ such that for any $s\in\N$ and any set $A\subset\Z^s$ there exists $\varepsilon>0$ and a F\o lner sequence $\Phi$, for which at least one of the following hold: 
    \begin{enumerate}
        \item We have
        \[ d_*\Big(\big\{n\in\Z^s :d^*(A\cap(A-n))>\varepsilon \big\}\Big)\geq(2+\delta)d^*(A). \]  
        \item We have $d_\Phi(A\cap P)>d(P)\left(\tfrac12-\eta\right)$, where $P$ is a co-set of some finite index subgroup of $\mathbb{Z}^s$.
        \item There exists a one-dimensional Bohr set $B\subset\Z^s$ such that $d_\Phi(A\triangle B)<\eta$.
    \end{enumerate} 
    \end{named}

Given $\eta>0$, choose $\eta'<\eta/3$ and let $\delta'>\epsilon'>0$ be sufficiently small such  that \cref{iteratecor} holds, and let $\delta\in(0,\delta')$ and $A\subset\Z^s$.
    Apply the correspondence principle (\cref{lemma_correspondence}) to obtain a F\o lner sequence $\Phi$, a system $(X,\mu,T)$ and $a\in X$, $E\subset X$ as described by that lemma.
    Then apply the Jacobs-de Leeuw-Glicksberg decomposition (\cref{lemma_jdlgdecomposition}) to write $1_E=f_c+f_{wm}$ where $f_{wm}$ is weak-mixing and $f_c:X\to[0,1]$ is compact. 
    Combining \cref{cor_correspondence} and \cref{cor_jdlg} (with $\rho\equiv1$), it follows that for every $\epsilon>0$, we have
    \begin{equation}\label{eq_ignorewm}
        d^*\left(\left\{n\in\Z^s :d^*\big(A\cap(A-n)\big)<\int_Xf_c\cdot T^nf_c\d\mu -\epsilon\right\}\right)=0.
    \end{equation}
    
    Fix now $\epsilon_1>0$ sufficiently small depending only on $\eta$ and $A$, namely satisfying 
    
    \[\epsilon_1<\min\left(\frac{(\epsilon')^2}{36},\ d^*(A)\,\frac{\delta'-\delta}{6},\ d^*(A)\,\epsilon'(\eta-\eta'),\ \eta-3\eta'\right).\]
    Since $f_c$ is compact, there exists a finite linear combination of eigenfunctions $g'$ satisfying
    \begin{equation*}
        \left\|f_c-g'\right\|_{L^2}<\epsilon_1.
    \end{equation*}
    Replacing $g'$ with its real part if necessary (keeping in mind that the real part of a trigonometric polynomial is again a trigonometric polynomial) the above inequality only gets stronger, so we may assume that $g'$ takes values in $\R$.
    Let $g_1,\dots,g_m$ be the eigenfunctions with $|g_i(x)|=1$ for every $i$ and $\mu$-a.e. $x$, and let $c_1,\dots,c_m\in\C$ be the coefficients satisfying $g'=\sum_{i=1}^mc_ig_i$.
    As $(X,\mu,T)$ has topological eigenfunctions, we may assume that the functions $g_i$ are continuous for all $i$.
    We use \cref{lemma_Kroneckerfactor} to find a closed
    subgroup $K$ of $\T^m$, elements $\rho_1, \dots, \rho_m \in \mathbb{S}^1$, a homomorphism $\theta: \mathbb{Z}^s \to K$ and a continuous factor map $\pi':X\to K$ satisfying $g_i(x)= \rho_i e(e_i\cdot\pi'(x))$ and $\pi'(T^n x)=\pi'(x)+\theta(n)$ for all $n \in \mathbb{Z}^s$. Moreover, $K$ is a closed subgroup of $\T^m$ and hence it can be written as $K=H \times\T^d$ for some $d\in\N_0$ and some finite abelian group $H$. From the construction, the function $F_0(t):=\sum_{i=1}^m \rho_i c_ie(e_i\cdot t)$ is a Lipschitz function satisfying $g'=F_0\circ\pi'$.
    Letting $\pi(x)=\pi'(x)-\pi'(a)$ and $F_1(t)=F_0(t+\pi'(a))$ we have $\pi(a)=0_K$ and $g'=F_1\circ\pi$.
    Now let $F:=\max(\min(F_1,1),0)$, which is again continuous and takes values in $[0,1]$, and define
    \begin{equation}\label{eq_gisF}
        g:=F\circ\pi.
    \end{equation}
    Since $f_c$ takes values in $[0,1]$, we have $|f_c-g|\leq|f_c-g'|$ pointwise, and hence
    \begin{equation}\label{eq_trigPolapprox}
        \left\|f_c-g\right\|_{L^2}<\epsilon_1.
    \end{equation}

     Split the homomorphism $\theta:\Z^s\to K=H\times\T^d$ as $\theta(n)=(\theta_1(n),\theta_2(n))$ with $\theta_1(n)\in H$ and $\theta_2(n)\in\T^d$.
        For each $h\in H$, let $X_h:=\pi^{-1}(\{h\}\times\T^d)$ and note that $T^na\in X_h$ if and only if $\theta_1(n)=h$.
        Combining \eqref{eq_trigPolapprox} with Markov's inequality it follows that the set
        \begin{equation*}
            H_0:=\left\{h\in H:\int_{X_h}\big|f_c-g\big|^2\d\mu<\frac{\epsilon_1}{|H|}\right\}
        \end{equation*}
        has $|H_0|>(1-\epsilon_1)|H|$.

        We define 
        \[\tilde f_c=f_c\cdot1_{\pi^{-1}(H_0\times\T^d)},\qquad \tilde g:=g\cdot1_{\pi^{-1}(H_0\times\T^d)}\qquad \tilde F=F\cdot 1_{H_0\times\T^d},\] 
        noting that $\|f_c-\tilde f_c\|_{L^2}<\sqrt{\epsilon_1}$
        and for any $h \in H$, one has
        \[ \int_{X_h} | \tilde f_c - \tilde g|^2 \d \mu < \varepsilon_1/|H|. \]

    We now invoke \cref{iteratecor} for the function $\tilde F$, which implies that one of three cases must hold. 
    The next three lemmas show that, depending on which case of \cref{iteratecor} occurs, the corresponding conclusion of \cref{maintheorem} follows. The case that the first conclusion of \cref{iteratecor} holds is recorded as the hypothesis of the following lemma.
    
    \begin{lemma}
    For each $h,h'\in H$ denote by $F_{h,h'}\in C(\T^d)$  the function
    \[F_{h,h'}:x\mapsto\int_{\T^d}\tilde F(h,y)\tilde F(h',y+x)\d m_{\T^d}(y).\]
        Suppose that there exists $h_0\in H$ 
        \begin{equation}\label{eq_lemmathefirst}
            \E_{h\in H}m_{\T^d}\Big(\big\{ x \in K : F_{h,h_0}(x) > \epsilon'\big\}\Big) \geq (2+ \delta')\cdot\int_K\tilde F\d m_K.   
        \end{equation} 
        Then 
        \[ d_*\left(\left\{n\in\Z^s :d^*(A\cap(A-n))>\frac{\varepsilon'-3\sqrt{\epsilon_1}}{|H|} \right\}\right)\geq(2+\delta)d^*(A). \]  
    \end{lemma}
        \begin{proof}

        Choose $\varepsilon''\in(\varepsilon'/2,\varepsilon')$ so that the boundary of the sets $L_h:=\big\{ x \in \T^d : F_{h,h_0}(x) > \varepsilon''\big\}$ have measure zero for each $h\in H$ (keeping in mind that at most countable many values of $\varepsilon''$ might produce a set $L_h$ whose boundary has positive measure).
        Let $C_h:=\{n\in \Z^s:\theta(n)\in \{h_0-h\}\times L_h\}$.
        We warn that $C_h$ may be the empty set (and indeed $C_h=\emptyset$ whenever $h\notin H_0$)!
We deduce from \cref{lemma_uniquelergodicrotation} that 
            \begin{equation}\label{eq_proofmaindensityCh}
                d_*(C_h)
            =
            \tfrac1{|H|}m_{\T^d}(L_h).
            \end{equation}

        For a fixed $h\in H$, if $n\in C_h$ then $\theta_1(n)= h_0-h$ and 
        $F_{h,h_0}(\theta_2(n))>\epsilon''$.
        Hence, when $n\in C_h$,
        \begin{equation}\label{eq_proofmaindensitygTg}
            \begin{aligned}\epsilon''
            &<
            \int_{\T^d}\tilde F(h,y)\tilde F(h_0,y+\theta_2(n))\d m_{\T^d}(y)
        =
        \int_{\T^d}\tilde F(h,y)\tilde F\big((h,y)+\theta(n)\big)\d m_{\T^d}(y)
        \\&=
        {|H|}\int_{\{h\}\times\T^d}\tilde F(z)\tilde F\big(z+\theta(n)\big)\d m_{K}(z)
        =
        {|H|}\int_{X_h}\tilde g\cdot T^n\tilde g\d\mu,
        \end{aligned}
        \end{equation}
        where the first equality follows from the fact that $h_0=h+\theta_1(n)$, the second equality follows from the fact that the restriction of $m_K$ to $\{h\}\times\T^d$ is $\frac1{|H|}\delta_h\otimes m_{\T^d}$, 
        and the last equality follows from \eqref{eq_gisF} and the facts that $\pi(T^nx)=\pi(x)+\theta(n)$ and $\pi\mu=m_K$.

For every $h\in H$, using the Cauchy-Schwarz inequality twice in \eqref{eq_proofmaindensitygTg} it follows that for every $n\in C_h$ we have
\[\int_{X_h}f_c\cdot T^nf_c\d\mu \geq  \int_{X_h} \tilde f_c\cdot T^n \tilde f_c\d\mu>\frac1{|H|}(\epsilon''-2{\sqrt{\epsilon_1}}).\]
In view of \cref{cor_jdlg} (with $f=1_E$ and $\rho=1_{X_h}$), this implies that, for every $h\in H$,
\[d^*\left(\left\{n\in C_h:\mu(E\cap T^{-n}E\cap X_h)<\frac1{|H|}(\epsilon''-3{\sqrt{\epsilon_1}})\right\}\right)
=0.\]
Since $E\subset X$ corresponds to $A\subset\Z^s$ as described in \cref{lemma_correspondence}, it follows that
\[d^*\left(\left\{n\in C_h:d^*\big(A\cap(A-n)\cap \theta_1^{-1}(h)\big)<\frac1{|H|}(\epsilon''-3{\sqrt{\epsilon_1}})\right\}\right)
=0.\]
Letting $C=\bigcup_{h\in H}C_h$, it follows that 
\[d^*\left(\left\{n\in C:d^*\big(A\cap(A-n)\big)<\frac1{|H|}(\epsilon''-3{\sqrt{\epsilon_1}})\right\}\right)
=0.\]
Since the $C_h$ are pairwise disjoint we conclude that
\[d_*\left( \left\{n\in C :d^*(A\cap(A-n))>\frac1{|H|}(\epsilon''-3{\sqrt{\epsilon_1}})\right\}\right)
\geq
\sum_{h\in H}d_*(C_h).\]

        Since 
        \[ \int_K\tilde F\d m_K\geq\int_X\tilde f_c\d\mu-\epsilon_1\geq\mu(E)-2\epsilon_1=d^*(A)-2\epsilon_1 ,\]
        it follows from \eqref{eq_lemmathefirst} and \eqref{eq_proofmaindensityCh} that 
        \begin{equation*}
           \sum_{h\in H}d_*(C_h)
           =
           \E_{h\in H}m_{\T^d}(L_h)
           \geq
           (2+\delta')\big(d^*(A)-2\epsilon_1\big)
        \end{equation*}
and hence we conclude that 
\[d_*\left( \left\{n\in\Z^s :d^*(A\cap(A-n))>\frac1{|H|}(\epsilon''-3{\sqrt{\epsilon_1}})\right\}\right)
\geq
(2+\delta')\big(d^*(A)-2\epsilon_1\big).\]
        As $\epsilon''\geq\epsilon'/2$ and $\epsilon_1\leq d^*(A)\frac{\delta'-\delta}4$, this gives the desired conclusion.
    \end{proof}

The second possible conclusion from Theorem \ref{iteratecor} implies that
\[  \frac1{|H|}\left|\left\{h\in H:\int_{\T^d}F(h,x)\d m_{\T^d}(x)\geq\frac12-\eta'\right\}\right| \geq  \frac1{|H|}\left|\left\{h\in H:\int_{\T^d}\tilde F(h,x)\d m_{\T^d}(x)\geq\frac12-\eta'\right\}\right|\geq2\alpha\epsilon'.\]
In this case, we use the following lemma.

    \begin{lemma}
    Suppose we have 
    \[\frac1{|H|}\left|\left\{h\in H:\int_{\T^d}F(h,x)\d m_{\T^d}(x)\geq\frac12-\eta'\right\}\right|\geq2\alpha\epsilon'.\]
         Then there is a coset $P$ of some finite index such that $d_\Phi(A\cap P)>d(P)(\tfrac12-\eta)$.
    \end{lemma}
    \begin{proof} 
    Note that $K = H \times \mathbb{T}^d$. For any $\ell \in H$, we see that  the set $\{\ell\}\times\T^d\subset K$ is a clopen set.  Since $\pi$ is continuous, the pre-image $Q_\ell:=\pi^{-1}(\{\ell\}\times\T^d)$ is a clopen subset of $X$. It follows that 
    \[ T^na\in Q_\ell \ \ \Leftrightarrow \ \ \pi(T^n a) = \pi(a) + \theta(n)  \in \{\ell\}\times\T^d . \] 
Since $\pi(a)=0_K$, we may set $P_{\ell} = \{ n \in \mathbb{Z}^s : \theta(n) \in \{\ell\} \times \mathbb{T}^d \}$. Note that $P_{\ell}$ is precisely a co-set of some finite index subgroup of $\mathbb{Z}^s$. Moreover,  we have $n\in A\cap P_{\ell}$ if and only if $T^na\in E\cap Q_\ell$.
Since $a$ is a generic point along $\Phi$ and $Q_\ell\cap E$ is a clopen set, we conclude that
$$d_\Phi(A\cap P_{\ell})=d_\Phi(\{n\in\Z^s:T^na\in E\cap Q_\ell\})=\mu(E\cap Q_\ell)=\int_X1_{Q_\ell}(f_c+f_{wm})\d\mu.$$
Note that $1_{Q_\ell}$ is periodic and hence compact.
Since $f_{wm}$ is weak mixing, it follows that they are orthogonal, and hence that
\begin{equation}  \label{important1}
d_\Phi(A\cap P_{\ell})
=
\int_{Q_\ell}f_c\d\mu.
\end{equation}
Combining \eqref{eq_gisF} and \eqref{eq_trigPolapprox} we have
\begin{eqnarray*}
    \epsilon&>&\|f_c-F\circ\pi\|_{L^2}
\geq
\|f_c-F\circ\pi\|_{L^1}
= 
\sum_{\ell=1}^q\int_{Q_\ell}|f_c-F\circ\pi|\d\mu
\\&\geq&
\sum_{\ell=1}^q\left|\int_{Q_\ell}f_c\d\mu-\int_{\{\ell\}\times\T^d}F\d m_K\right|
=
\sum_{\ell=1}^q\left|\int_{Q_\ell}f_c\d\mu-\frac1q\int_{\T^d}F(\ell,x)\d m_{\T^d}(x)\right|.
\end{eqnarray*}

Noting \eqref{important1}, we see that for each $\ell$ satisfying 
\begin{equation}\label{eq_case2discreteproofA-A} \int_{\mathbb{T}^d}F(\ell,x)  \d m_{\T^d}(x) \geq \frac12- \eta' ,
        \end{equation}
either $d_\Phi(A\cap P_{\ell})>\tfrac1q(\tfrac12-\eta)$ or we have
\begin{equation}\label{eq_proof_thm_main_discrete_5}
    \left|\int_{Q_\ell}f_c\d\mu-\frac1q\int_{\T^d}F(\ell,x)\d m_{\T^d}(x)\right|\geq \frac1q(\eta-\eta').\end{equation}
As there are $2qd^*(A)\epsilon'$ many $\ell$ satisfying \eqref{eq_case2discreteproofA-A}, they cannot all satisfy \eqref{eq_proof_thm_main_discrete_5} (if they did, their total contribution would be $2d^*(A)\epsilon'(\eta-\eta')>\epsilon$). We conclude that there exists at least one $\ell\in H$ for which $d_\Phi(A\cap P_{\ell})>\tfrac1q(\tfrac12-\eta)$, finishing the proof.
    \end{proof}

The third possible conclusion from Theorem \ref{iteratecor} is that 
\[ \E_{h\in H}  \int_{\mathbb{T}^d} \Big|\tilde F(h,x ) - 1_{I_h}\big(\varphi(x)\big) \Big| \d m_{\T^d}(x)  < 2\eta'.  \]
Since $\tilde F=F\cdot 1_{H_0\times\T^d}$ and $F: H \times \mathbb{T}^d \to [0,1]$ and $|H_0| > |H|(1 - \varepsilon_1)$, we can replace $\tilde{F}$ by $F$ in the above at the cost of a factor of $\varepsilon_1$. In this case, we use the following lemma.
        
 \begin{lemma}
     Suppose that there exists a non-trivial homomorphism $\varphi: \mathbb{T}^d \to \mathbb{T}$ and for each $h \in H$, an interval $I_h \subset \mathbb{T}$, such that  
        \[ \E_{h\in H}  \int_{\mathbb{T}^d} \Big|F(h,x ) - 1_{I_h}\big(\varphi(x)\big) \Big| \d m_{\T^d}(x)  < 3\eta'. \]
        Then there exists a one-dimensional Bohr set $B\subset\Z^s$ such that $d_\Phi(A\triangle B)<\eta$.
 \end{lemma}
    \begin{proof}
        Let 
    $$U:=\bigcup_{\ell=1}^q\pi^{-1}(\{\ell\}\times\varphi^{-1}(I_\ell)).$$
    Since both $\pi$ and $\varphi$ are continuous and preserve the measure, and since 
    the boundary of the pre-image (under a continuous map) of a set is contained in the pre-image of the boundary of that set, it follows that the boundary of $U$ has measure zero and hence $1_U$ is Riemann integrable, so that 
    $$\mu(U)=d_\Phi(\{n\in\Z^s:T^na\in U\}).$$
    On the other hand, $B:=\{n\in\Z^s:T^na\in U\}$ is a one dimensional Bohr set. 
    Indeed, let $\tilde \varphi:H\times\T^d\to H\times\T$ be the homomorphism $\tilde \varphi(\ell,t)=(\ell,\varphi(t))$ and let $\psi:\Z^s \to H\times\T$ be the homomorphism $\psi(n)=\tilde\varphi(\theta(n))$.
    Then $B=\psi^{-1}(V)$, where
    $$V=\bigcup_{\ell \in H} (\{\ell\}\times I_\ell), 
    $$
    is a non-empty open subset of $H\times\T$ (keeping in mind that $\pi(a)=0_K$).
    
    Note that $A\triangle B=\{n\in\Z^s:T^na\in E\triangle U\}$.
    Since $E$ is clopen, this in turn implies that
    $$d_\Phi(A\triangle B)
    =
    \mu(U\triangle E)
    =
    \int_X1_U\cdot(1-1_E)+1_E\cdot(1-1_U)\d\mu.
    $$
    On the other hand, $1_E=f_c+f_{wm}$ where $f_{wm}$ is weak mixing and $1_U$ is compact.
    Therefore, $f_{wm}$ is orthogonal to both $1_U$ and the constant $1$, so that
    \[
    d_\Phi(A\triangle B)
    =
    \int_X1_U\cdot(1-f_c)+f_c\cdot(1-1_U)\d\mu
    \]
    Since $f_c$ takes values in $[0,1]$ we have the identity
    \[1_U\cdot(1-f_c)+f_c\cdot(1-1_U)=|f_c-1_U|\]
    so that
    \[d_\Phi(A\triangle B)
    =
    \int_X|f_c-1_U|\d\mu
    =
    \E_{\ell \in H} \int_{\T^d}\big|F(\ell,x)-1_{I_\ell}\circ\varphi(x)\big|d m_{\T^d}(x)
    <3\eta'. \qedhere
    \]
    \end{proof}

\section{A structure theorem over the twisted torus} \label{struct1}

We begin by recalling our setup to describe our structure theorem over the twisted torus.  Let $q,d \in \mathbb{N}$, let $H = \{ h_1, \dots, h_q\}$ be a finite, abelian group with $|H| = q$, let $K = H \times \mathbb{T}^d$. 
Denoting by $m_{\T^d}$ the normalized Haar measure on $\mathbb{T}^d$, the normalized Haar measure $m_K$ on $K$ is characterized by 
\[ m_K\left( \bigcup_{i=1}^q \big(\{h_i\} \times S_i\big) \right) = \frac1q \sum_{i=1}^q m_{\T^d}(S_i) \]
for all measurable sets $S_1, \dots, S_q \subseteq \mathbb{T}^d$. 
Given bounded measurable functions $F,G : {\mathbb{T}^d} \to \mathbb{R}$, recall that $F*G : {\mathbb{T}^d} \to \mathbb{R}$ is defined as
\[ F*G(x) = \int_K F(y) G(x-y)  \d m_{\mathbb{T}^d}(y)\]
for all $x \in {\mathbb{T}^d}$. Our main aim of the next three sections is to develop the tools to prove Theorem \ref{iteratecor}. We begin by recording the following intermediate structure theorem that allows for analysis of convolutions of two different functions.

\begin{theorem} \label{maininversetheorem}
    Let $\alpha_1, \alpha_2 ,\eta',\delta',\epsilon'\in (0,1)$ 
    be such that $\eta'<\min(\alpha_1,\alpha_2)$, $\delta'$ is sufficiently small in terms of $\eta'$, and $\varepsilon'$ is sufficiently small in terms of $\delta'$.  
    
    Let $F_1, F_2 : K \to [0,1]$ be continuous functions such that 
    \[ \int_K F_1 \d m_K = \alpha_1 \ \ \text{and} \ \ \int_K F_2 \d m_K = \alpha_2. \]
    Then there exist $1 \leq i,j \leq 2$ with $\{i,j\} = \{1,2\}$ such that one of the following must hold. 
    \begin{enumerate}
        \item \label{lng1}
        There exists some $1 \leq l \leq q$ such that
        \[ q^{-1} \sum_{s=1}^q m_{\mathbb{T}^d}(\{ x \in \mathbb{T}^d: (F_i(h_s, \cdot) * F_j(h_l, \cdot))(x) \geq \varepsilon' \}) \geq \alpha_j + \alpha_i ( 1+ \delta').   \]
        \item \label{lng2}
        There exists a non-trivial continuous homomorphism $\varphi: \mathbb{T}^d \to \mathbb{T}$, some $h_0\in H$, an interval $I\subseteq\T$ and, for each $h\in H$, an interval $I_h\subseteq \mathbb{T}$ such that  
        \[ \E_{h\in H}  \int_{\mathbb{T}^d} \big|F_j(h,\cdot ) - 1_{I_h}\circ\varphi \big| \d m_{\T^d}  < \eta'  \ \ \text{and} \ \  \int_{\mathbb{T}^d} \big|F_i(h_0, \cdot) - 1_{I}\circ\varphi\big| \d m_{\T^d} < \eta' .\]
        \item \label{lng3}
        There exist $h,h'\in H$ such that
        \[ \int_{\mathbb{T}^d}  F_i(h,\cdot) + F_j(h',\cdot)  \d m_{\T^d} \geq 1- \eta' . \]
    \end{enumerate}
\end{theorem}

Applying Theorem \ref{maininversetheorem} with $F_1 = F$ and $F_2 = F^*$ immediately delivers the following corollary.

\begin{corollary} \label{singletsetinverse}
     Let $1 > \eta' > \delta' > \varepsilon'$
    be positive real numbers such that $\delta'$ is sufficiently small in terms of $\eta'$, and $\varepsilon'$ is sufficiently small in terms of $\delta'$.  Let $F : K \to [0,1]$ be a continuous function satisfying 
    \[ \alpha:=\int_K F \d m_K >0. \]
    Then  one of the following must hold. 
    \begin{enumerate}
        \item \label{lng1}
         There exists some $1 \leq l \leq q$ such that
        \[ q^{-1} \sum_{s=1}^q m_{\mathbb{T}^d}(\{ x \in \mathbb{T}^d: (F(h_s, \cdot) * F^*(h_l, \cdot))(x) \geq \varepsilon' \}) \geq \alpha( 2+ \delta').   \]
        \item \label{lng2}
        There exists some non-trivial continuous homomorphism $\varphi: \mathbb{T}^d \to \mathbb{T}$ and, for each $h\in H$, an interval $I_h \subseteq \mathbb{T}$ such that  
        \[ \E_{h\in H} \int_{\mathbb{T}^d} \big|F(h,\cdot ) - 1_{I_h}\circ\varphi \big| \d m_{\T^d}  < 2\eta'. \]
        \item \label{lng3}
        There exist some $h,h'\in H$ such that
        \[ \int_{\mathbb{T}^d}  F(h,\cdot)+F(h',\cdot) \d m_{\T^d} \geq 1 - \eta' . \]
        \end{enumerate}
\end{corollary}

\begin{proof}[Proof of Corollary \ref{singletsetinverse}]
Note that for all $h \in H$, we have
\[ \int_{\mathbb{T}^d} F^*(h,x) \d x = \int_{\mathbb{T}^d} F(-h, x) \d x \ \ \text{and} \ \ \int_K F^* \d m_K = \int_K F \d m_K=\alpha.    \]
Furthermore, for any interval $I \subseteq \mathbb{T}$ and any non-trivial continuous homomorphism $\varphi: \mathbb{T}^d \to \mathbb{T}$, we have
\[ \int_{\mathbb{T}^d} \big|F^*(h,\cdot) - 1_{I}\circ\varphi \big| \d m_{\T^d} = \int_{\mathbb{T}^d} \big|F(-h,\cdot) - 1_{-I}\circ\varphi\big| \d m_{\T^d}   \]
    Thus, if $\eta' <  \alpha$, our desired conclusion precisely follows from Theorem \ref{maininversetheorem}, after possibly replacing $I_h$ by $-I_h$. 
    If $\alpha \leq \eta'$, then we can let $I_h$ be arbitrary intervals of length $\eta'$ in $\mathbb{T}$ and let $\varphi : \mathbb{T}^d \to \mathbb{T}$ be an arbitrary non-trivial continuous homomorphism. 
    Now, note that
    \begin{align*}
        \E_{h\in H} \int_{\mathbb{T}^d} \big|F(h,\cdot ) - 1_{I_h}\circ\varphi \big| \d m_{\T^d}  & \leq \E_{h\in H} \int_{\mathbb{T}^d} \big|F(h,\cdot )\big| \d m_{\T^d}+  \E_{h\in H} \int_{\mathbb{T}^d} \big|1_{I_h}\circ\varphi \big| \d m_{\T^d} \\ 
        & = \alpha + \eta' \leq 2 \eta'. 
    \end{align*}  
    This is precisely the conclusion recorded in \eqref{lng2}, and so, we are done.
\end{proof}

We can now derive Theorem \ref{iteratecor} from Corollary \ref{singletsetinverse}.

\begin{proof}[Proof of Theorem \ref{iteratecor}]
Suppose, for the sake of a contradiction, that \cref{iteratecor} is false for some $F:K\to[0,1]$ and $1>\eta'>\delta'>\epsilon'$.
In particular, the set 
\[H_0:=\left\{h\in H:\int_{\T^d}F(h,\cdot)\d m_{\T^d}\geq\frac12-\eta'\right\}\]
has less than $2\alpha\epsilon'|H|$ elements.
Let $G=F\cdot1_{(H\setminus H_0)\times\T^d}$.
Then $\alpha':=\int_KG\d m_K\geq\alpha(1-2\epsilon')$.

Apply now \cref{singletsetinverse} to $G$ and $\alpha'$, with parameters $1>\eta'/2>2\delta'>\epsilon'$.
If \eqref{lng1} holds, then setting $h' = h_l$, we see that
\begin{align*}
         \mathbb{E}_{h \in H} m_{\mathbb{T}^d}(\{ x \in \mathbb{T}^d: (F(h, \cdot) * F^*(h', \cdot))(x) \geq \varepsilon' \}) & \geq \mathbb{E}_{h \in H} m_{\mathbb{T}^d}(\{ x \in \mathbb{T}^d: (G(h, \cdot) * G^*(h', \cdot))(x) \geq \varepsilon' \}) \\
         & \geq \alpha'(2 + 2\delta')  > \alpha(2 + 2\delta' - 3 \varepsilon') \geq \alpha(2 + \delta'),
    \end{align*}  
    contradicting the assumption that \eqref{lng1} in \cref{iteratecor} does not hold for $F$.
    If \eqref{lng2} holds, then 
    \begin{align*}
         \E_{h\in H} \int_{\mathbb{T}^d} \big|F(h,\cdot ) - 1_{I_h}\circ\varphi \big| \d m_{\T^d}
         &\leq
         \E_{h\in H} \int_{\mathbb{T}^d} \big|G(h,\cdot ) - 1_{I_h}\circ\varphi \big| \d m_{\T^d}+2\epsilon'\alpha
         \\=\eta'+2\epsilon'\alpha\leq 2\eta', 
    \end{align*} 
     contradicting the assumption that \eqref{lng2} in \cref{iteratecor} does not hold for $F$.
     If \eqref{lng3} holds, then there exists $h\in H$ with 
     \[\int_{\T^d}G(h,\cdot)\d m_{\T^d}\geq1/2-\eta'/4.\]
     However, if $h\in H_0$ then 
     \[\int_{\T^d}G(h,\cdot)\d m_{\T^d}=0,\]
     and if $h\notin H_0$ then $G=F$ in the co-set $\{h\}\times\T^d$ which implies that
      \[\int_{\T^d}F(h,\cdot)\d m_{\T^d}\geq1/2-\eta'/4.\]
      This contradicts the construction of $H_0$ and the contradiction finishes the proof of the theorem.
\end{proof}

Thus our main aim for the rest of this paper is to prove Theorem \ref{maininversetheorem}.

\section{Proof of Theorem \ref{maininversetheorem}} \label{struct2}

Fix $\alpha, \beta \in (0,1)$ and let 
\begin{equation} \label{rd4}
0<\eta<\min\{\alpha, \beta\}/10^3
\end{equation}
Then let $\delta>0$ be sufficiently small in terms of $\eta$ and let $0<\varepsilon < \min\{\delta^{10}, \alpha \delta^{3/2}\}/10^2$.
Let $f_1, \dots, f_q, g_1, \dots, g_q : \mathbb{T}^d \to [0,1]$ be  continuous functions such that  
\begin{equation} \label{ehh}
 \E_{i=1}^q \int_{\T^d} f_i\d m_{\T^d} = \alpha  \ \ \text{and} \ \ \E_{i=1}^q \int_{\T^d} g_i\d m_{\T^d} = \beta 
\end{equation}
Let $\alpha(i) = \int_{\T^d} f_i\d m_{\T^d}$ and $\beta(i) = \int_{\T^d} g_i\d m_{\T^d}$ for all $1 \leq i \leq q$. 
For every $\lambda >0$, define 
\[ S_{f,\lambda} = \{ 1 \leq i \leq q : \alpha(i) \geq \lambda \} \ \ \text{and} \ \ S_{g, \lambda} = \{ 1 \leq i \leq q : \beta(i) \geq \lambda \} . \]
Note that
\begin{equation} \label{when1}
|S_{f, \lambda}| \geq   |S_{f, \lambda}| \max_{1 \leq i \leq q} \alpha(i)  \geq \sum_{i=1}^q \int f_i - \lambda q = (\alpha - \lambda) q. 
\end{equation}

For every $1 \leq i \leq   q$,  let 
\[  A_i = \{ x \in \mathbb{T}^d : f_i(x) >  \delta^{10} \} \ \ \text{and} \ \ B_i = \{ x \in \mathbb{T}^d : f_i(x) > 1 - \delta^{1/2}\}.  \]
Similarly, let $1\leq i_0 \leq q$ be some index such that $\beta(i_0) \geq \beta(i)$ for all $1 \leq i \leq q$. We write $g= g_{i_0}$ and 
\[ \beta' = \beta(i_0) \geq  \beta  \ \ \text{and} \ \ A' =  \{ x \in \mathbb{T}^d : g(x) >  \delta^{10} \} \ \ \text{and} \ \ B' = \{ x \in \mathbb{T}^d : g(x) > 1 - \delta^{1/2}\}.  \]
Since $f_i$ is continuous,  we see that $A_i$ and $B_i$ are open sets,  and hence measurable. A similar comment holds for $A'$ and $B'$.

\begin{proposition} \label{inversekneser}
Suppose that
\begin{equation} \label{hyp4}
|S_{f, \varepsilon}| \geq |S_{g, \varepsilon} |.
\end{equation}
Then one of the following must hold. 
\begin{enumerate}
\item \label{expansion} We have
\[  \sum_{i=1}^q   m_{\mathbb{T}^d}( x \in \mathbb{T}^d : \ g* f_{i} (x)  > \varepsilon^4/10^4 \})    \geq ( \beta + \alpha(1 + \delta^{3/2}/4) )q .  \]
\item \label{2dimstruct} We have 
\begin{equation} \label{crcon1}
    m_{\mathbb{T}^d}(A'\setminus B') < \delta^{1/2} \ \ \text{and} \ \ \beta - \delta^{10} \leq m_{\mathbb{T}^d}(A') < 1 - 100 \eta. 
\end{equation} 
Moreover, for at least $(1 - \delta^{1/2})|S_{f, 10 \eta}|$ many indices $i \in S_{f,10\eta}$, we have: 
\begin{equation}  \label{crcon2}
m_{\mathbb{T}^d}(A_i \setminus B_i) < \delta^{1/2}
\end{equation}
and some continuous surjective homomorphism $\varphi_i : \mathbb{T}^d \to \mathbb{T}$ and some intervals $I_i, J_i \subseteq \mathbb{T}$ such that
\begin{equation} \label{crcon3}
m_{\mathbb{T}^d}(A_i \Delta \varphi_i^{-1}(I_i)) < \eta \ \ \text{and} \ \ m_{\mathbb{T}^d}(A' \Delta \varphi_i^{-1}(J_i)) < \eta. 
\end{equation}

\item \label{1dimstruct} We have $\beta(j) + \alpha(i)   \geq 1 - 10\eta $ for some $1 \leq i,j \leq q$.
\end{enumerate}
\end{proposition}

Conclusion \eqref{expansion} above can be seen as the \emph{expansion case}, while conclusions \eqref{2dimstruct} and \eqref{1dimstruct} can be seen as the \emph{2-dimensional} and \emph{1-dimensional structure cases} respectively.

We will also use the following lemma to homogenise the homomorphisms described in Conclusion \eqref{2dimstruct} of Proposition \ref{inversekneser}.

\begin{lemma} \label{wrp89}
    Let $\gamma \in (0, 1/10^3)$.  Let $J_1, J_2 \subseteq \mathbb{T}$ be intervals with $m_\T(J_1), m_\T(J_2) \in [10 \gamma, 1- 10\gamma]$ and let $\varphi_1, \varphi_2 : \mathbb{T}^d \to \mathbb{T}$ be continuous non-trivial homomorphisms. Suppose $|m_\T(J_1) - m_\T(J_2)| < 2 \gamma$.
    Then either $\varphi_1 = \pm\varphi_2$ or $m_{\T^d}( \varphi_1^{-1}(J_1) \Delta \varphi_2^{-1}(J_2)) \geq 3\gamma$.
\end{lemma}

With these in hand, we are now ready to prove Theorem \ref{maininversetheorem}.

\begin{proof}[Proof of Theorem \ref{maininversetheorem}]
    Given $\eta',\delta',\epsilon'$, let $\eta, \delta, \varepsilon$ satisfy 
    \begin{equation} \label{choiceparameter}
    \eta' = 10^3 \eta \ \ \text{and} \ \ \varepsilon' = \varepsilon^4/10^4 \ \ \text{and}  \ \ \delta' = \delta^{3/2}/4.
    \end{equation}
    Let $i\in\{1,2\}$ be the index that maximizes the cardinality of the set
    \[\left \{ h\in H : \int_{\mathbb{T}^d} F_i(h,\cdot) d m_{\T^d} \geq \varepsilon \right \}
    ,  \]
    and let $j = 3-i$. 
    For every $h_s \in H$, define $f_s(x) = F_i(h_s,x)$ and $g_s(x) = F_{j}(h_s,x)$ for all $x \in \mathbb{T}^d$. Our definition of $i$ precisely ensures that \eqref{hyp4} holds. Moreover, we see that 
    \[ \alpha = q^{-1} \sum_{l=1}^q \int_{\mathbb{T}^d} f_l = \alpha_i \ \ \text{and} \ \ \beta = q^{-1} \sum_{l=1}^q \int_{\mathbb{T}^d} g_l = \alpha_j. \]
    
    We now apply Proposition \ref{inversekneser}. Suppose that we are in the case when \eqref{expansion} holds in the conclusion of Proposition \ref{inversekneser}. In particular, this means there exists some $1 \leq l \leq q$ such that
  \[ \sum_{s=1}^q   m_{\mathbb{T}^d}( x \in \mathbb{T}^d : \ (F_j(h_l,\cdot) * F_{i}(h_s,\cdot)) (x)  > \varepsilon^4/10^4 \})    \geq ( \alpha_j + \alpha_i(1 + \delta^{3/2}/4) )q . \]
    Substituting our choices of $\varepsilon'$ and $\delta'$ from \eqref{choiceparameter} in the above inequality 
     deliver the estimate recorded in \eqref{lng1} in the conclusion of Theorem \ref{maininversetheorem}.

     Next, suppose that we are in the case when \eqref{1dimstruct} holds in the conclusion of Proposition \ref{inversekneser}. This means that we can find some $1 \leq l,l' \leq q$ such that
     \[ \int_{\mathbb{T}^d} ( F_i(h_l,x) + F_j(h_{l'},x)) \d m_{\T^d}(x)  = \int_{\mathbb{T}^d} f_{l}(x) \d m_{\T^d}(x)  + \int_{\mathbb{T}^d} g_{l'}(x) \d m_{\T^d}(x)  = \alpha(l) + \beta(l') \geq 1 - 10 \eta. \]
    Our choice of $\eta$ in \eqref{choiceparameter} delivers the content of \eqref{lng3} in the conclusion of Theorem \ref{maininversetheorem}.

     Hence, finally suppose that we are in the case when \eqref{2dimstruct} holds in the conclusion of Proposition \ref{inversekneser}. Let $S$ be the set of all $l \in S_{f,10\eta}$ such that 
     \[m_{\mathbb{T}^d}(A_l \setminus B_l) < \delta^{1/2} \ \ \text{and}  \ \ m_{\mathbb{T}^d}(A_l \Delta \varphi_l^{-1}(I_l)) < \eta \  \ \text{and} \ \ m_{\mathbb{T}^d}(A' \Delta \varphi_l^{-1}(J_l)) < \eta , \]
     for some continuous surjective homomorphism $\varphi_l : \mathbb{T}^d \to \mathbb{T}$ and some intervals $I_l, J_l \subseteq \mathbb{T}$. Since we know that \eqref{2dimstruct} holds, we see that $|S| \geq (1 - \delta^{1/2}) |S_{f, 10 \eta}|$. Writing $S' = S \setminus S_{f, 10 \eta}$ and $S'' = \{1,2,\dots, q\} \setminus S_{f,10 \eta}$, we get that $|S'| \leq \delta^{1/2} |S_{f, 10 \eta}| < \delta^{1/2} q$. Fix some $l_0 \in S$. For each $l \in S' \cup S''$, let $I_l = [0, \varepsilon]$ and let $\varphi_l = \varphi_{l_0}$.    Thus, we have
     \begin{equation} \label{spn1}
     q^{-1}\sum_{l \in S'}  \int_{\mathbb{T}^d} |F_i(h_l,x ) - 1_{\varphi^{-1}(I_l)}(x) )| \d m_{\T^d}(x)  \leq q^{-1} \sum_{l \in S'} 2 \leq 2 \delta^{1/2}. 
     \end{equation}
     Moreover, if $s \in S''$, then 
     \[ \int_{\mathbb{T}^d} F_i(h_s, x) \d m_{\T^d}(x)  = \int_{\mathbb{T}^d} f_s(x) = \alpha(s) < 10 \eta, \]
     and so, 
     \begin{align} \label{spn2}
     q^{-1} \sum_{l \in S''} \int_{\mathbb{T}^d} |F_i(h_l,x ) - 1_{\varphi^{-1}(I_l)}(x) )| \d m_{\T^d}(x)   & \leq  q^{-1}\sum_{l \in S''} \int_{\mathbb{T}^d} (|F_i(h_l,x )| + |1_{\varphi^{-1}(I_l)}(x) |) \d m_{\T^d}(x)  \nonumber \\
     & \leq  q^{-1}|S''| (10 \eta +  \varepsilon) \leq 10 \eta + \varepsilon. 
     \end{align}
     Now, for any $l \in S$, note that 
     \[ \int_{\mathbb{T}^d} |F_i(h_l,x) - 1_{\varphi_l^{-1}(I_l)}(x)| \d m_{\T^d}(x)  = \int_{\mathbb{T}^d \setminus \varphi^{-1}(I_l)} f_l(x) \d m_{\T^d}(x) + \int_{\varphi_l^{-1}(I_l) } |f_l(x) - 1| \d m_{\T^d}(x)  .\]
     Since $f_l(x) < \delta^{10}$ for all $x \in \mathbb{T}^d \setminus A_l$ and $m_{\mathbb{T}^d}(A_l \Delta \varphi_l^{-1}(I_l)) < \eta$, we get that
     \[ \int_{\mathbb{T}^d \setminus \varphi^{-1}(I_l)} f_l(x) \d m_{\T^d}(x)  \leq \int_{ A_l \setminus \varphi^{-1}(I_l)} f_l(x) + \int_{\mathbb{T}^d \setminus A_l} f_l(x) < \eta + \delta^{10} . \]
     Moreover, since $m_{\mathbb{T}^d}(A_l \setminus B_l) < \delta^{1/2}$ and $m_{\mathbb{T}^d}(A_l \Delta \varphi_l^{-1}(I_l)) < \eta$ and $1 - \delta^{1/2} < f_l(x) \leq 1$ for all $x \in B_l$, we have that
     \[ \int_{\varphi_l^{-1}(I_l)} |f_l(x) - 1| \d m_{\T^d}(x)  \leq \int_{A_l} |f_l(x) - 1| \d m_{\T^d}(x)  + 2\eta \leq \int_{B_l} |f_l(x) - 1|\d m_{\T^d}(x)   + 2(\eta + \delta^{1/2}) <  3(\eta + \delta^{1/2}). \]
     Putting the above estimates together gives us
     \begin{equation} \label{spn3} 
     q^{-1}\sum_{l \in S} \int_{\mathbb{T}^d} |F_i(h_l,x) - 1_{\varphi_l^{-1}(I_l)}(x)| \d m_{\T^d}(x)  \leq \max_{l \in S} \int_{\mathbb{T}^d} |F_i(h_l,x) - 1_{\varphi_l^{-1}(I_l)}(x)| \d m_{\T^d}(x)  < 4(\eta + \delta^{1/2}) . 
     \end{equation}
     Combining \eqref{spn1}, \eqref{spn2} and \eqref{spn3} gives us
     \begin{equation} \label{pst1}
     q^{-1} \sum_{l \in \mathbb{Z}/q\mathbb{Z}} \int_{\mathbb{T}^d} |F_i(h_l,x) - 1_{\varphi_l^{-1}(I_l)}(x)| \d m_{\T^d}(x)  < 14(\eta + \delta^{1/2} + \varepsilon) < 15 \eta < \eta' 
     \end{equation}
     where we have used the fact that $\varepsilon, \delta$ are sufficiently small in terms of $\eta = \eta'/10^3$. 
     
    Similarly, since for any $l \in S$ we have
      \begin{equation} \label{twopaths}
      m_{\mathbb{T}^d}(A'\setminus B') < \delta^{1/2} \ \ \text{and} \ \ \beta - \delta^{10} \leq m_{\mathbb{T}^d}(A') < 1 - 100 \eta \ \ \text{and} \ \ m_{\mathbb{T}^d}(A' \Delta \varphi_l^{-1}(J_l)) < \eta ,
      \end{equation}
      one can prove that 
      \begin{equation}  \label{pst2}
          \int_{\mathbb{T}^d} |F_j(h_{i_0}, x) - 1_{\varphi_l^{-1}(J_l)} | \d m_{\T^d}(x)  < \eta'. 
      \end{equation}
      We will now prove that for any $l \in S$, either $\varphi_l = \varphi_{l_0}$ or $\varphi_l = - \varphi_{l_0}$. In the latter case, we may use the fact that $\varphi_l^{-1}(I_l) = (-\varphi_l)^{-1}(-I_l)$ to suitably modify $I_l$ for suitable choices of $l \in S$ so as to ensure that $\varphi_l = \varphi_{l_0}$ for all $l \in S$. Putting this together with \eqref{pst1} and \eqref{pst2} will finally dispense the content of \eqref{lng2} in the conclusion of Theorem \ref{maininversetheorem}.

      In order to prove the former claim, let $l \in S \setminus \{l_0\}$.  Since $m_{\mathbb{T}^d}(A' \Delta \varphi_l^{-1}(J_l))< \eta$ and $m_{\mathbb{T}^d}(A' \Delta \varphi_{l_0}^{-1}(J_{l_0}) < \eta$, we see that $m_{\mathbb{T}^d}(\varphi_l^{-1}(J_l) \Delta \varphi_{l_0}^{-1}(J_{l_0}) ) < 2 \eta$; indeed $m_{\mathbb{T}^d}(X\Delta Y) = \int_{\mathbb{T}^d} |1_X - 1_Y|$ for all measurable sets $X, Y \subseteq \mathbb{T}^d$. This immediately implies that 
      \[ |m_{\mathbb{T}^d}(J_l) - m_{\mathbb{T}^d}(J_{l_0})| = |m_{\mathbb{T}^d}(\varphi_l^{-1}(J_l)) - m_{\mathbb{T}^d}(\varphi_{l_0}^{-1}(J_{l_0}) )|  < 2\eta . \]
      Moreover, noting \eqref{twopaths}, we see that
      \[ 99 \eta \leq  \beta - \delta^{10} - \eta \leq  m_{\mathbb{T}^d}(J_l) = m_{\mathbb{T}^d}(\varphi_l^{-1}(J_l)) \leq 1- 99 \eta , \]
      where as before, we use the hypothesis that $\delta$ is sufficiently small in terms of $\eta$ and $\eta$ is sufficiently small in terms of $\beta$. The previous bounds allow us to use Lemma \ref{wrp89} with $\gamma = 99\eta/10$, in which case, we get that either $\varphi_l = -\varphi_{l_0}$ or $\varphi_l = \varphi_{l_0}$ or $m_{\mathbb{T}^d}(\varphi_{l}^{-1}(J_l) \Delta \varphi_{l_0}^{-1}(J_{l_0})) \geq 20\eta$. The last of these cannot hold since we have $m_{\mathbb{T}^d}(\varphi_l^{-1}(J_l) \Delta \varphi_{l_0}^{-1}(J_{l_0}) ) < 2 \eta$, and so, we have proven our claim.
\end{proof}

Thus, it suffices to prove Proposition \ref{inversekneser} and Lemma \ref{wrp89}.


\section{Proof of Proposition \ref{inversekneser}} \label{struct3}

In this section, we will prove Proposition \ref{inversekneser}. We will need the following version of Kneser's inequality due to Tao, see \cite[Corollary 1.2]{Ta2018}.
\begin{lemma} \label{tao1}
Let $\lambda  \in (0,1)$,  let $A, B \subseteq \mathbb{T}^d$ be measurable sets such that $\lambda < m_{\mathbb{T}^d}(A)^2, m_{\mathbb{T}^d}(B)^2$. Then 
 \[ m_{\mathbb{T}^d}( \{ x \in \mathbb{T}^d : 1_A * 1_B (x)  \geq  \lambda \}) \geq \min\{1,m_{\mathbb{T}^d}(A) + m_{\mathbb{T}^d}(B) \} - 2\lambda^{1/2} .\]
\end{lemma}

We will also need the following consequence of Tao's inverse Kneser result, see \cite[Theorem 1.3]{Ta2018}.

\begin{lemma} \label{tao2}
    Let $\eta >0$ and suppose that $\delta >0$ is
sufficiently small depending on $\eta>0$. Then, for any measurable subsets $A, B \subset \mathbb{T}^d$ satisfying
\[ \eta < m_{\mathbb{T}^d}(A), m_{\mathbb{T}^d}(B) , 1- m_{\mathbb{T}^d}(A) - m_{\mathbb{T}^d}(B) \ \ \text{and} \ \  m_{\mathbb{T}^d}( \{ x \in \mathbb{T}^d : 1_A * 1_B(x) \geq  \delta \}) \leq m_{\mathbb{T}^d}(A) + m_{\mathbb{T}^d}(B) + \delta, \]
one can find some continuous surjective homomorphism $\varphi: \mathbb{T}^d \to \mathbb{T}$ and intervals $I,J \subseteq \mathbb{T}$ such that
\[ m_{\mathbb{T}^d}(A \Delta \varphi^{-1}(I)) , m_{\mathbb{T}^d}(B \Delta \varphi^{-1}(J )) \leq  \eta. \]
\end{lemma}

\begin{proof}[Proof of Proposition \ref{inversekneser}]
We will assume that neither conclusion \eqref{1dimstruct} holds nor conclusion \eqref{2dimstruct} holds, and then prove that subsequently conclusion \eqref{expansion} must hold. 

  Note that for any $\lambda >0$, we have
\begin{equation} \label{memorybox}
 \{ x \in \mathbb{T}^d :   g* f_{i}(x) > \lambda  \varepsilon^2/100^2\}  \supseteq  \{ x \in \mathbb{T}^d :   1_{A'}* 1_{A_{i}}(x) > \lambda \} 
 \end{equation}
Thus, if $m_{\mathbb{T}^d}(A'), m_{\mathbb{T}^d}(A_{i}) \geq \varepsilon$, then Lemma \ref{tao1} implies that
\begin{align*}
    m_{\mathbb{T}^d}( \{ x \in \mathbb{T}^d :   g* f_{i}(x) >   \varepsilon^4/100^2\}) \geq \min\{1, m_{\mathbb{T}^d}(A') + m_{\mathbb{T}^d}(A_{i}) \} - 2\varepsilon .
\end{align*} 
But also we have
\[ m_{\mathbb{T}^d}(B_s) + (1 - \delta^{1/2}) m_{\mathbb{T}^d}(A_s\setminus B_s) + \delta^{10}  \geq \int f_s ,  \]
and so, 
 \begin{equation} \label{ldn1}
     m_{\mathbb{T}^d}(A_s) \geq \alpha(s) + \delta^{1/2} m_{\mathbb{T}^d}(A_s \setminus B_s)  - \delta^{10}.
 \end{equation}
 One can obtain a similar lower bound for $m_{\mathbb{T}^d}(A')$.  Substituting these estimates into the preceding discussion gives us the following characterisation: if $m_{\mathbb{T}^d}(A'), m_{\mathbb{T}^d}(A_{i}) \geq \varepsilon$, then either we have
 \begin{equation} \label{zim1}
 m_{\mathbb{T}^d}(A' \setminus B'), m_{\mathbb{T}^d}(A_{i} \setminus B_{i}) < \delta^{1/2} 
 \end{equation}
 and
 \begin{align} \label{zim2}
 m_{\mathbb{T}^d}( \{ x \in \mathbb{T}^d :   g* f_{i}(x) >   \varepsilon^4/100^2\})  &  \geq \min \{1, \beta' + \alpha(i)  \} - 2\delta^{10} -2 \varepsilon \geq \beta' + \alpha(i)   - 2\delta^{10} - 2\varepsilon.
 \end{align}
 or we have
 \begin{align} \label{zim3}
 m_{\mathbb{T}^d}( \{ x \in \mathbb{T}^d :   f_i * f_{i'}(x) >   \varepsilon^4/100^2\}) &  \geq  \min \{1, \beta' + \alpha(i) + \delta  - 2\delta^{10} \} - 2\varepsilon \geq  \beta' + \alpha(i) + \delta  - 2\delta^{10} - 2\varepsilon .
 \end{align}
 Here, we were able to remove the minimum--against--$1$ conditions since for any $1 \leq i \leq q$, we have $\alpha(i) + \beta' < 1 - 10\eta$; the latter following from the negation of conclusion \eqref{1dimstruct}.
 We call the above \emph{the first characterisation}.

Similarly, suppose $m_{\mathbb{T}^d}(A_i), m_{\mathbb{T}^d}(A_{i'}) \geq \eta$. Then Lemma \ref{tao2} implies that
either 
\begin{equation} \label{mer1}
    m_{\mathbb{T}^d}(A_i) + m_{\mathbb{T}^d}(A') > 1 - \eta
\end{equation}
or
\begin{align} \label{mer2}
m_{\mathbb{T}^d}( x \in \mathbb{T}^d :g* f_{i}(x) > \delta \varepsilon^2/100^2 )  & \geq m_{\mathbb{T}^d}(A') + m_{\mathbb{T}^d}(A_{i}) + \delta \geq \beta' + \alpha(i) + \delta - 2\delta^{10}
\end{align}
or there exists some continuous surjective homomorphism $\varphi: \mathbb{T}^d \to \mathbb{T}$ and some intervals $J,I\subseteq \mathbb{T}$ such that
\begin{equation}  \label{mer3}
m_{\mathbb{T}^d}(A' \Delta \varphi^{-1}(J)) , m_{\mathbb{T}^d}(A_{i} \Delta \varphi^{-1}(I)) \leq \eta .
\end{equation}
We call this the \emph{second characterisation}. Note that even if condition \eqref{mer3} holds, we still have
\[ m_{\mathbb{T}^d}( \{ x \in \mathbb{T}^d :   g* f_{i}(x) >   \varepsilon^4/100^2\})  \geq \beta' + \alpha(i) - 2\delta^{10} - 2\varepsilon, \]
by simply applying the first characterisation. 

 We will first consider the sums $A' + A_s$, where $s \in S_{f, 10 \eta}$. In this endeavour, let $S \subseteq S_{f, 10 \eta}$ be the set of all $s \in S_{f, 10 \eta}$ such that \eqref{crcon2} and \eqref{crcon3} hold. Since we have assumed that conclusion \eqref{2dimstruct} does not hold in Proposition \ref{inversekneser}, we know that either one of the inequalities in \eqref{crcon1} does not hold or we must have $|S| < (1- \delta^{1/2})|S_{f, 10 \eta}|$. 

Thus, first consider the case when the first inequality in \eqref{crcon1} does not hold. This means that for any $s \in S_{f, 10 \eta}$, if we apply the first characterisation, then \eqref{zim3} must hold. Now, assume that the first inequality holds in \eqref{crcon1}. In this case, for any $s \in S_{f, 10 \eta}$, either we have \eqref{zim3} hold or we must have \eqref{zim1} and \eqref{zim2} hold. In the latter subcase, we get that
 \[ \beta' = \int g\geq (1 - \delta^{1/2}) m_{\mathbb{T}^d}(B') > (1- \delta^{1/2}) m_{\mathbb{T}^d}(A') - \delta^{1/2} \]
 where the last step uses the fact that the first inequality in \eqref{crcon1} holds. The above inequality  consequently combines with the negation of Conclusion \eqref{1dimstruct} to give 
 \[ m_{\mathbb{T}^d}(A') < \beta' + 2\delta^{1/2} < 1 - \max_{i} \alpha(i) - 8 \eta 
 \leq 1 - \alpha - 8 \eta \leq 1 - 100 \eta . \]
To summarise, we see that either \eqref{crcon1} holds or for all $s \in S_{f,10 \eta}$, we have \eqref{zim3} hold.

Now, let's analyse the former case further and so, suppose \eqref{crcon1} holds and consider the set $S$. If $|S| \geq (1 - \delta^{1/2})|S_{f,10 \eta}|$, then conclusion \eqref{2dimstruct} will hold in Proposition \ref{inversekneser} will hold, so we may assume that $|S| < (1 - \delta^{1/2})|S_{f, 10 \eta}|$. In this case, let $s \in S_{f,10\eta} \setminus S$. For any such $s$, either \eqref{crcon2} does not hold or \eqref{crcon3} does not hold. If \eqref{crcon2} does not hold, then by the first characterisation, we must have \eqref{zim3} hold. Similarly, if \eqref{crcon3} does not hold, then we must have \eqref{mer2} hold in the second characterisation. Indeed \eqref{mer1} cannot hold since if it did, then  
\begin{align*}
\beta' + \alpha(i) &  =\int g+  \int f_i \geq ( 1 - \delta^{1/2}) m_{\mathbb{T}^d}(B')  + ( 1 - \delta^{1/2}) m_{\mathbb{T}^d}(B_i) \\
& \geq (1 - \delta^{1/2}) (m_{\mathbb{T}^d}(A') + m_{\mathbb{T}^d}(A_i)) - m_{\mathbb{T}^d}(A_i \setminus B_i)  - m_{\mathbb{T}^d}(A' \setminus B') \\
& \geq (1 - \delta^{1/2}) (1- \eta) - 2\delta^{1/2} \geq 1 - \eta - 3\delta^{1/2},
\end{align*}
which would mean that conclusion \eqref{1dimstruct} in Proposition \ref{inversekneser} holds (since $\delta^{1/2}$ is small enough in terms of $\eta$) contradicting our initial assumptions. 

Thus, we have learnt that if \eqref{crcon1} holds, then for any $s \in S_{f,10 \eta} \setminus S$, either \eqref{zim3}  or \eqref{mer2} holds. Hence, if \eqref{crcon1} holds, then
\begin{align*} \label{grb35}
\sum_{s \in S_{f,10 \eta} \setminus S} m_{\mathbb{T}^d}( x \in \mathbb{T}^d : g* f_{s} (x) > \varepsilon^4/10^4 \}) &  \geq \sum_{s \in S_{f,10 \eta} \setminus S} ( \beta' + \alpha(i) + \delta - 2 \delta^{10} - 2\varepsilon)  \\
& > \sum_{s \in S_{f,10 \eta} \setminus S} ( \beta' + \alpha(i))  + (\delta/2) |S \setminus S_{f,10 \eta}|   \\
& \geq \sum_{s \in S_{f,10 \eta} \setminus S} ( \beta' + \alpha(i))  + (\delta^{3/2}/2) |S_{f, 10 \eta}|. 
\end{align*}
Now, for any $s \in S$, simply apply Lemma \ref{tao1} as in the first characterisation to deduce that
\[ m_{\mathbb{T}^d}( x \in \mathbb{T}^d : g* f_{s} (x) > \varepsilon^4/10^4 \}) \geq \beta' + \alpha(i) -  \varepsilon.  \]
Summing this for all $s \in S$ and combining it with the preceding inequality gives us 
\begin{align} \label{wine1}
\sum_{s\in S_{f, 10 \eta}} m_{\mathbb{T}^d}( x \in \mathbb{T}^d : g* f_{s} (x) > \varepsilon^4/10^4 \}) & \geq \beta' |S_{f, 10 \eta}| + \sum_{s \in S_{f, 10 \eta}} \alpha(s)  + (\delta^{3/2}/2  - 2\varepsilon)|S_{f, 10 \eta}| .
\end{align}

Summarising the entirety of the above discussion: we either have \eqref{zim3} hold for all $s \in S_{f, 10 \eta}$ or \eqref{wine1} holds. Moreover, if \eqref{zim3} holds for all $s \in S_{f, 10 \eta}$, then upon summing \eqref{zim3} for all $s \in S_{f,10 \eta}$, we again recover the conclusion in \eqref{wine1}. Hence, \eqref{wine1} always holds true.

We now consider $m_{\mathbb{T}^d}(\{x \in \mathbb{T}^d: g * f_s(x) > \varepsilon^4/10^4\})$
, where $s \in S_{f, \varepsilon} \setminus S_{f, 10 \eta}$. Here, we apply Lemma \ref{tao1} as in the first characterisation to deduce that
\begin{align*}
m_{\mathbb{T}^d}(\{x \in \mathbb{T}^d: g * f_s(x) > \varepsilon^4/10^4\}) 
& \geq m_{\mathbb{T}^d}(\{ x \in \mathbb{T}^d: g(x) > \varepsilon/5\}) +m_{\mathbb{T}^d}(\{ x \in \mathbb{T}^d: f_s(x) > \varepsilon/5\}) -  \varepsilon \\
& \geq \beta' + \alpha(s)  - \varepsilon
\end{align*}
for all $s \in S_{f, \varepsilon}\setminus S_{f, 10 \eta}$. Summing this over all such $s$, we get that
\begin{align} \label{wine2}
\sum_{s \in S_{f, \varepsilon} \setminus S_{f, 10 \eta}} m_{\mathbb{T}^d}( x \in \mathbb{T}^d : g* f_{s} (x)  > \varepsilon^4/10^4 \}) & \geq \beta' |S_{f, \varepsilon} \setminus S_{f, 10 \eta}| + \sum_{s \in S_{f, \varepsilon} \setminus S_{f, 10 \eta}} \alpha(s)  - \varepsilon |S_{f, \varepsilon} \setminus S_{f, 10 \eta}| \nonumber   .
\end{align}
Combining the above with \eqref{wine1} (since this is always true), we see that
\begin{align*}
  \sum_{s \in S_{f, \varepsilon}}   m_{\mathbb{T}^d}( x \in \mathbb{T}^d : g * f_{s} (x)  > \varepsilon^4/10^4 \}) & \geq \sum_{s \in S_{f, \varepsilon}} ( \beta' +   \alpha(s) ) + \delta^{3/2} |S_{f, 10 \eta}|/2 - 2\varepsilon q.
\end{align*}
At this point, we use \eqref{when1} and \eqref{hyp4} to deduce that
\[ \sum_{s \in S_{f, \varepsilon}} ( \beta' +   \alpha(s) )  \geq \sum_{s \in S_{g, \varepsilon}} \beta' + \sum_{s \in S_{f, \varepsilon}} \alpha(s) \geq \sum_{s \in S_{g, \varepsilon}} \beta(s) + \sum_{s \in S_{f, \varepsilon}} \alpha(s) \geq (\beta + \alpha)q - 2 \varepsilon q.  \]
Combining this with the preceding inequality and the fact that $|S_{f, 10 \eta}| \geq (\alpha - 10 \eta)q \geq \alpha q/2$, we get that
\begin{align*}
\sum_{s \in S_{f, \varepsilon}}   m_{\mathbb{T}^d}( x \in \mathbb{T}^d : g* f_{s} (x)  > \varepsilon^4/10^4 \}) & \geq (\beta + \alpha + \alpha \delta^{3/2}/3) q -  4 \varepsilon q \\
& \geq (\beta + \alpha ( 1 + \delta^{3/2}/4))q. 
\end{align*}
This is immediately delivers Conclusion \eqref{expansion}.
\end{proof}


\section{Proof of Lemma \ref{wrp89}} \label{struct4}

For each $1 \leq i \leq 2$, let $a_i \in \mathbb{Z}^d \setminus \{0\}$ be a vector such that $\varphi_i(x) = a_i \cdot x$ for all $x \in \mathbb{T}^d$.
Consider the map $\Phi: \mathbb{T}^d \to \mathbb{T}^2$ given by $\Phi(x) = (\varphi_1(x), \varphi_2(x))$ for every $x \in  \mathbb{T}^d$. 
Now, if $a_1, a_2$ are linearly independent, then $\Phi$ is a continuous surjective homomorphism. In particular, 
\begin{align*}
m_{\T^d}\big(\varphi_1^{-1}(J_1) \Delta \varphi_2^{-1}(J_2)\big) & \geq m_{\T^d}\big(\big\{x \in \mathbb{T}^d : \Phi(x) \in J_1 \times (\mathbb{T} \setminus J_2)\big\}\big) = m_{\T^2}\big(J_1 \times (\mathbb{T} \setminus J_2) \big)\\
& = m_{\T}(J_1)\big(1 - m_{\T}(J_2)\big) \geq m_{\T}(J_1)\big(1 - m_{\T}(J_1) - 2\gamma\big)  \\
& \geq m_{\T}(J_1)\big(1 - m_{\T}(J_1)\big) - 2\gamma.
\end{align*}
Since $10 \gamma \leq m_{\T}(J_1) \leq 1 - 10\gamma$, we see that the above lower bound is always at least $3 \gamma$, and so, we are done in this case.

Thus, we may assume that $a_1 = \lambda a_2$ for some $\lambda \in \mathbb{Q}$. 
This means that $a_1 = g_1 b$ and $a_2 = g_2 b$ where $b \in \mathbb{Z}^d\setminus\{0\}$ is a primitive vector and $g_1, g_2 \in \mathbb{Z}$ are non-zero integers. To finish the proof our aim now is to prove that $|g_1| = |g_2|$. 

Note that
\begin{align} \label{lane45} 
m_{\T^d}\big( \varphi_1^{-1}(J_1)  \Delta \varphi_2^{-1}(J_2)\big)   & = \int_{\mathbb{T}^d} \Big|1_{g_1^{-1} J_1}(b\cdot x) -1_{g_2^{-1} J_2}(b \cdot x) \Big| \d m_{\T^d}(x) \nonumber \\
& = \int_{\mathbb{T}}   \Big|1_{g_1^{-1} J_1}  - 1_{g_2^{-1} J_2} \Big| \d m_{\T} = m_{\T}\big( (g_1^{-1} J_1) \Delta (g_2^{-1} J_2)\big ).  
\end{align}
At this point, we will use a Fourier analytic argument and so, for any bounded function $f : \mathbb{T} \to \mathbb{C}$, we define $\widehat{f} : \mathbb{Z} \to \mathbb{C}$ by setting
\[ \widehat{f}(k) = \int_{\mathbb{T}} f(x) e( xk) \d x \]
for all $k \in \mathbb{Z}$. 
Now if $|g_1| \neq |g_2|$, then we may assume without loss of generality that $1 \leq |g_1| < |g_2|$. 
Writing $n = |g_1|$, $m = |g_2|$ and $J_1=[u,u+\sigma_1]$, $J_2=[v,v+\sigma_2]$, we see that 
\[ g_1^{-1} J_1 =[u/n, (u+ \sigma_1)/n] + \{0, 1/n, 2/n, \dots, 1-1/n\} \]
and
\[ g_2^{-1} J_2 =[v/m, (v+ \sigma_2)/m] + \{0, 1/m, 2/m, \dots, 1-1/m\}. \]
Thus, for any $k \in \mathbb{Z} \setminus \{0\}$, we have
\[  \widehat{1_{g_1^{-1} J_1}}(k) =   
\sum_{0 \leq j \leq n-1} e(k j/n) \int_{u/n}^{(u+ \sigma_1)/n}  e( k x) \d x = \frac{e(uk/n)(e(k\sigma_1 /n) - 1)}{2 \pi i k} \sum_{0 \leq j\leq n-1} e(k j/n).    \]
In particular, since $\sigma_1 = m_{\mathbb{T}^d}(J_1) \in (10\gamma,  1-10\gamma)$, we have
\[|\widehat{1_{g_1^{-1} J_1}}(n)| = (2\pi)^{-1} |e(\sigma_1) - 1| = \pi^{-1} |\sin (\pi \sigma_1)| \geq 2^{-1}\min\{1- \sigma_1, \sigma_1\} \geq  5\gamma,\]
while
\[ \widehat{1_{g_2^{-1}J_2} }(n) =  \frac{e(vn/m)(e(n\sigma_2 /m) - 1)}{2 \pi i n} \sum_{0 \leq j\leq m-1} e(nj/m) = 0\]
because $1 \leq n < m$.  Thus, noting \eqref{lane45} and applying triangle inequality, we get that
\[5\gamma \leq | \widehat{1_{g_1^{-1} J_1}}(n) - \widehat{1_{g_2^{-1}J_2} }(n)| 
\leq 
\int_{\mathbb{T}} |{1_{g_1^{-1} J_1}}(x) - {1_{g_2^{-1}J_2} }(x)| \d x = m_\T\big( (g_1^{-1}J_1 )\Delta (g_2^{-1} J_2)\big).\]
This gives the desired bound.

\end{document}